\documentclass[12pt, a4paper]{article}
\usepackage[margin=1.83cm]{geometry}
\usepackage{amsmath,amssymb,amsthm,booktabs,array,setspace,xcolor,authblk}
\usepackage{float}
\usepackage{hyperref}
\hypersetup{
  colorlinks=true,
  linkcolor={red!80!black},
  citecolor={blue!80!black},
  urlcolor={blue!80!black},
}
\allowdisplaybreaks[1.6]
\newtheorem{Theorem}{Theorem}[section]
\newtheorem{Proposition}[Theorem]{Proposition}
\newtheorem{Corollary}[Theorem]{Corollary}
\newtheorem{Lemma}[Theorem]{Lemma}

\newcommand{\B}{\mathcal{B}}
\newcommand{\LL}{\mathcal{L}}
\newcommand{\MM}{\mathcal{M}}
\newcommand{\OO}{\mathcal{O}}
\newcommand{\PP}{\mathcal{P}}
\newcommand{\T}{\mathcal{T}}
\newcommand{\UU}{\mathcal{U}}
\newcommand{\FF}{\mathbb{F}}
\newcommand{\Z}{\mathbb{Z}}
\newcommand{\Q}{\mathbb{Q}}
\newcommand{\E}{\mathbb{E}}
\newcommand{\Prob}{\mathbb{P}}
\newcommand{\one}{\mathbf{1}}
\newcommand{\bd}{\partial}
\newcommand{\sm}{\setminus}
\DeclareMathOperator{\lcm}{lcm}
\DeclareMathOperator{\sgn}{sgn}
\DeclareMathOperator{\supp}{supp}

\numberwithin{equation}{section}

\begin{document}

\title{Deterministic polynomial-time constructions of Steiner systems $S(t,t+1,v)$}
\author[a]{Fengzhu Cui}
\author[a,b]{Tao Feng \thanks{Supported by NSFC under Grant 12271023}}
\author[a]{Hengrui Liu}
\author[a]{Lei Xu}
\author[a]{Shikang Yu}
\author[a]{Binwei~Zhao}

\affil[a]{School of Mathematics and Statistics,
Beijing Jiaotong University, Beijing 100044, P. R. China}

\affil[b]{Hebei Provincial Key Laboratory of Mathematical
Theory and Analysis for Network and Data Science,
Beijing Jiaotong University, Beijing 100044, P. R. China}

\affil[ ]
{{fz.cui@bjtu.edu.cn},
{tfeng@bjtu.edu.cn},
{henryleo@bjtu.edu.cn},
{xuxinlei@bjtu.edu.cn},
{healthyu@bjtu.edu.cn},
{binweizhao@qq.com}}

\renewcommand*{\Authfont}{\normalfont\normalsize}
\renewcommand*{\Affilfont}{\small\it}
\date{}

\maketitle

\begin{abstract}
In this paper we give a deterministic construction of Steiner systems $S(t,t+1,n)$ for every integer $t\geq4$ and every admissible order $n=3^{3\ell}-h$, where $\ell$ and $h$ are integers satisfying $\ell\geq3t+5$ and $0\leq h\leq\lcm(1,\ldots,t+1)-t$. In particular, for each $t\geq4$ we obtain infinitely many Steiner systems $S(t,t+1,n)$, including one with $n<3^{9t+15}$. For fixed $t$ the blocks of each system can be listed in time polynomial in $n$.
\end{abstract}

\section{Introduction}

Let $1\leq t\leq k\leq n$ be integers. A \emph{Steiner system} $S(t,k,n)$ is a pair $(X,\B)$, where $X$ is an $n$-set of points and $\B$ is a collection of $k$-subsets of $X$, called blocks, such that every $t$-subset of $X$ is contained in exactly one block. The system has \emph{strength} $t$ and \emph{order} $n$. A Steiner system is \emph{nontrivial} if $1<t<k<n$. Counting the blocks through an $i$-subset of $X$ gives the necessary conditions
\begin{equation}\label{divisibility}
\binom{k-i}{t-i} \;\Big|\; \binom{n-i}{t-i} \qquad (0\leq i<t).
\end{equation}
An order $n$ satisfying~\eqref{divisibility} is called \emph{admissible} for $(t,k)$.

Among the classical examples of nontrivial Steiner systems of strength at least $5$ are the Witt systems $S(5,6,12)$ and $S(5,8,24)$~\cite{Witt}. Their derived systems are $S(4,5,11)$ and $S(4,7,23)$. In 1976 Denniston~\cite{Denniston} constructed Steiner systems $S(5,6,n)$ for $n\in\{24,48,84\}$ and an $S(5,7,28)$ using the groups $\mathrm{PSL}(2,q)$.

The existence of nontrivial Steiner systems of strength at least $6$ remained a longstanding open problem until 2014, when Keevash~\cite{Kexist} proved that for any fixed integers $1\leq t<k$ there exists an integer $n_0(t,k)$ such that an $S(t,k,n)$ exists for every admissible $n\geq n_0(t,k)$. Subsequently, Glock, K\"uhn, Lo and Osthus~\cite{GKLO} gave a combinatorial proof via iterative absorption, and Delcourt and Postle~\cite{DP} gave a proof via refined absorption (see also~\cite{Postle}). The dependence of the threshold $n_0(t,k)$ on $t$ and $k$ is also of interest. Keevash~\cite[Section~10]{Kshort} asked whether one can take $\log n_0(t,k)=O\bigl(\binom{k}{t}\bigr)$ with an absolute implied constant, which would give $\log n_0(t,t+1)=O(t)$.

While the general existence theorem applies to Steiner systems of arbitrary strength, explicit examples of strength at least four remain scarce. As noted by Kiermaier, Kr\v{c}adinac and Wassermann~\cite{KKW}, only finitely many nontrivial Steiner systems of strength at least four had been explicitly constructed, all of strength four or five. In this paper we consider Steiner systems with the smallest nontrivial block size $t+1$. For every integer $t\geq4$ we give a deterministic polynomial-time algorithm for constructing an infinite family of Steiner systems $S(t,t+1,n)$, including a system of order less than $3^{9t+15}$.

The admissible orders for block size $t+1$ can be characterized by a single coprimality condition. Put $w=\lcm(1,\ldots,t+1)$. Yoshizawa~\cite[Lemma~1]{Yoshizawa} observed that the existence of an $S(t,t+1,n)$ implies $\gcd(n-t,w)=1$. By Lemma~\ref{admissible-equiv} this condition is equivalent to~\eqref{divisibility} for $k=t+1$. Our main result is as follows.

\begin{Theorem}\label{main-uniform}
Let $t,\ell,h$ be integers with $t\geq4$ and $\ell\geq3t+5$. Put $w=\lcm(1,\ldots,t+1)$ and $n=3^{3\ell}-h$. If $0\leq h\leq w-t$ and $\gcd(n-t,w)=1$, then there is a deterministic algorithm that lists the blocks of an $S(t,t+1,n)$ in $n^{O(t^3)}$ bit operations.
\end{Theorem}

For each $t\geq4$ we can choose the same value of $h$ for all $\ell\geq3t+5$. Let $g$ be the product of the primes at most $t+1$ other than $3$. Since $3g\mid w$ and $t(t+1)\mid w$, we have $0\leq w-g-t\leq w-t$. For every $\ell\geq1$, the integer $3^{3\ell}-w+g$ is congruent to $g$ modulo $3$ and to $3^{3\ell}$ modulo each prime divisor of $g$. Hence $\gcd(3^{3\ell}-w+g,w)=1$. Taking $h=w-g-t$ and $\ell=3t+5+j$ in Theorem~\ref{main-uniform} yields the following corollary.

\begin{Corollary}\label{family}
Let $t\geq4$ be an integer. Put $w=\lcm(1,\ldots,t+1)$ and let $g$ be the product of the primes at most $t+1$ other than $3$. For every integer $j\geq0$ there exists a Steiner system $S(t,t+1,3^{9t+15+3j}-w+g+t)$.
\end{Corollary}

Our algorithm starts with a zero-sum packing on the point set obtained by deleting $h$ points from $\FF_{3^\ell}^3$. By constructing a sparse integral decomposition of the uncovered $t$-subsets and suitably choosing trades on parallel lines, we modify the packing to obtain a Steiner system. An outline of the algorithm is given in Section~\ref{sec:outline}, and its details are presented in Sections~\ref{sec:sketch}--\ref{sec:proof}. In Section~\ref{sec:remarks} we discuss the orders and blocks of the resulting Steiner systems.

\section{Outline of the proof}\label{sec:outline}

Let $t,\ell,h$ and $w$ be as in Theorem~\ref{main-uniform}. Put $R=3^\ell$ and $V=\FF_R^3$. Our point set is $X=V\sm H$, where $H$ is any $h$-subset of $V$. Thus $|X|=R^3-h=3^{3\ell}-h=n$. A collection of $(t+1)$-subsets of $X$ covering each $t$-subset at most once is called a \emph{packing}. The uncovered $t$-subsets form its \emph{leave}. The construction proceeds in five steps.

\smallskip
\noindent\emph{Step 1. The zero-sum packing.} Let $\T$ consist of all $(t+1)$-subsets of $X$ with sum zero. For a $t$-subset $E$ of $X$ the only possible completion point is $-\sum_{x\in E}x$. Hence $\T$ is a packing whose leave $\LL$ consists of those $E$ for which $-\sum_{x\in E}x\in H\cup E$ (Section~\ref{sec:packing}).

\smallskip
\noindent\emph{Step 2. A sparse integral decomposition of the leave.} Adding a block through a member of $\LL$ may cover other $t$-subsets twice. We therefore seek integer weights $D_B$ on the $(t+1)$-subsets $B$ of $X$ such that for every $t$-subset $E$ of $X$,
$$
\sum_{B\supseteq E}D_B=
\begin{cases}
1 & \text{if } E\in\LL,\\
0 & \text{if } E\notin\LL.
\end{cases}
$$
Such a vector $D$ is an \emph{integral decomposition} of $\LL$. Each nonzero $D_B$ represents $|D_B|$ copies of $B$, to be added if $D_B>0$ and subtracted if $D_B<0$.

Since we can change the sum at any one $E$ by $\pm w$ without affecting the other sums (Section~\ref{sec:prelim}), we first solve the displayed equations modulo $w$ and then correct the sums one at a time.

To solve the congruences we use collections of weighted $t$-subsets in which the sum of the weights through each $(t-1)$-subset $S$ is divisible by $w$. We adjoin a common point $z$ outside their union to each member, keeping its weight. Each new $t$-subset $S\cup\{z\}$ then receives the sum of the weights through $S$, which is zero modulo $w$ (Section~\ref{sec:modular}).

Using a partition of $V$ into translates of a parabola, we choose the blocks in both stages so that the total number of signed copies through any $(t-1)$-subset is $O_t(R\log R)$ (Section~\ref{sec:sparse}).

\smallskip
\noindent\emph{Step 3. Point replacements and cancellation.} A block to be subtracted need not belong to $\T$. Replacing just one point leaves a $t$-subset $E$ unchanged. If $E\in\LL$, no block of $\T$ contains $E$. Otherwise every choice of the new point requires the removal of the same block through $E$.

For each signed copy of $B$ we assign distinct replacements in $X\sm B$ to its points. We take all blocks obtained by replacing one or more points, keeping the sign for an odd number of replacements and reversing it for an even number. Each $t$-subset of $B$ occurs once. Every other $t$-subset that occurs has two completions of opposite signs, one with the original point and one with its replacement.

By the equations in Step~2 we can pair each negative copy through a given $t$-subset $E$ with a distinct positive copy through $E$. In each pair we give the two points outside $E$ the same replacement $y$. The two copies of $E\cup\{y\}$ cancel. The only surviving single replacements are positive, one for each $E\in\LL$. Thus every remaining negative term contains at least two replacement points and retains at most $t-1$ original points (Section~\ref{sec:trades}).

\smallskip
\noindent\emph{Step 4. Trades on parallel lines.} View $V$ as a vector space over $\FF_3$. Let $C$ be a remaining negative term and $\eta$ the sum of its points. Suppose that $\eta\ne0$ and the lines $c+\FF_3\eta$, $c\in C$, are pairwise disjoint triples in $X$. Among the blocks meeting each line once, take those of sum zero and those of sum $\eta$. Given one point on each of $t$ lines, either sum determines a unique point on the remaining line. Hence each $t$-subset occurs equally often in the two collections, which form a \emph{trade}.

The first collection lies in $\T$ and the second contains $C$. Removing the first and inserting all blocks of the second except $C$ has the same effect on coverage as subtracting $C$ (Section~\ref{sec:sketch}).

We must satisfy the conditions on the lines for all trades and avoid repeated removals. Since $C$ retains at most $t-1$ original points, we can use the bound in Step~2 to estimate the probability of a repeated removal under random choices (Section~\ref{sec:trades}).

For each replacement we prepare a finite list of candidates. We start with the first entries. Whenever a test in Section~\ref{sec:trades} fails, we move to the next entry in each list involved. The probability estimates allow us to construct the lists deterministically so that the procedure terminates before any list is exhausted (Appendix~\ref{app:trees}).

\smallskip
\noindent\emph{Step 5. The resulting Steiner system.} We take the blocks remaining in $\T$, the positive terms of Step~3 and the blocks inserted in Step~4. Since no block is removed twice, all multiplicities are nonnegative. By Steps~2--4 every $t$-subset of $X$ is covered exactly once, giving an $S(t,t+1,n)$ (Section~\ref{sec:proof}).

\section{The zero-sum packing and trades}\label{sec:sketch}

Throughout the construction let $t\geq4$, $k=t+1$, $s=t-1$ and $w=\lcm(1,\ldots,k)$. For a finite set $Y$ denote by $\binom Yr$ the collection of its $r$-subsets. We call a $t$-subset a face.

\subsection{The uncovered faces}\label{sec:packing}

Put $R=3^\ell$, $V=\FF_R^3$ and $N=|V|=R^3$, where $\ell$ is a positive integer. Delete any set $H$ of $h$ points from $V$ and put $X=V\sm H$. We assume that $0\leq h\leq w-t$ and $n=N-h$ is admissible for $(t,k)$.

We use the three coordinates of $V$ over $\FF_R$ for the partition into parabolas in Section~\ref{sec:parabolic}. For the trades we regard $V$ as a $3\ell$-dimensional vector space over $\FF_3$, so that each line has three points.

As observed by Graham and Sloane~\cite{GS}, the $k$-subsets of an abelian group with a prescribed sum form a packing. Simkin~\cite{Simkin} used a zero-sum packing in characteristic two to construct Steiner systems in random hypergraphs. For $A\subseteq V$ write $\sigma(A)=\sum_{x\in A}x$. We take
$$
\T=\{B\in\textstyle\binom Xk:\sigma(B)=0\}.
$$
A face $E$ lies in a block of $\T$ if and only if $-\sigma(E)$ is a point of $X\sm E$.

\begin{Lemma}\label{leave-props}
The leave of the zero-sum packing on $X=V\sm H$ is
$$
\LL=\{E\in\textstyle\binom Xt:-\sigma(E)\in H\cup E\}.
$$
Every $(t-1)$-subset of $X$ is contained in at most $h+t$ faces of $\LL$.
\end{Lemma}

\begin{proof}
The criterion for $E$ to lie in a block of $\T$ gives the description of $\LL$. Fix an $s$-set $S$ and write $E=S\cup\{x\}$ with $x\in X\sm S$. For each $a\in S\cup H$ the equation $-\sigma(S)-x=a$ determines $x$. The only remaining possibility for $E\in\LL$ is $-\sigma(S)-x=x$. Since $2$ is invertible in $\FF_R$, this gives at most one further choice. There are at most $s+h+1=h+t$ choices in all.
\end{proof}

Even when few faces through an $s$-set are uncovered, inserting a block through one of them can cause repeated coverage at all its other faces. For example, let $t=6$ and delete the points $000$ and $001$, where $abc$ denotes the point $(a,b,c)$ of $\FF_3^3\subseteq V$. The face
$$
E=\{100,200,010,020,110,220\}
$$
has sum zero and its completion point $000$ has been deleted. Take any $y\in V\sm\FF_3^3$. For each $x\in E$ the zero-sum completion of $(E\sm\{x\})\cup\{y\}$ is $x-y$. This point lies outside $\FF_3^3$ and differs from $y$ since $x-y=y$ would imply $y=x/2\in\FF_3^3$. Thus inserting $E\cup\{y\}$ covers each of six other faces twice. Removing the six old blocks would in turn uncover other faces. In Section~\ref{sec:remarks} we return to this example and determine the six blocks that must be removed once $y$ is chosen.

\subsection{Trades on parallel lines}

We identify a collection of sets with its incidence vector and denote the all-one vector on faces by $\one$. For a vector $D$ of integer weights on the $k$-subsets of $X$ put $(\bd D)_E=\sum_{B\supseteq E}D_B$ for each face $E$. Since $\bd\T=\one-\LL$, we have
$$
\bd(\T+D)=\one\quad\Longleftrightarrow\quad\bd D=\LL.
$$
We call an integral solution $D$ of $\bd D=\LL$ an \emph{integral decomposition} of $\LL$. For each $B$ with $D_B\ne0$ we take $|D_B|$ copies of $B$, each with the sign of $D_B$.

Consider a single negative copy of a $k$-set $C$ in $D$. We wish to decrease the coverage of each face of $C$ by one without changing the coverage of any other face.

A \emph{trade}~\cite{KT} is a pair of disjoint collections of blocks in which each face occurs equally often in the two collections. We construct a trade with one collection contained in $\T$ and the other containing $C$.

Write $C=\{c_1,\ldots,c_k\}$ and put $\eta=\sigma(C)$. Translating one point of $C$ by $-\eta$ makes the sum zero. We allow each point to move on the line $c_i+\FF_3\eta$. Suppose that $\eta\ne0$ and that the $k$ lines are pairwise disjoint subsets of $X$. A $k$-set meeting each line in one point has the form
$$
C(u)=\{c_i+u_i\eta:1\leq i\leq k\},\qquad u\in\FF_3^k.
$$
Since $\sigma(C(u))=(1+\sum_i u_i)\eta$, define
\begin{align*}
\OO(C)&=\{C(u):u\in\FF_3^k,\ \textstyle\sum_i u_i=-1\},\\
\UU(C)&=\{C(u):u\in\FF_3^k,\ \textstyle\sum_i u_i=0\}.
\end{align*}
The parameter vectors form two orthogonal arrays of strength $t$ as in Teirlinck~\cite[Proposition~2.2]{Teirlinck}. To check the trade directly, choose one point on each of any $t$ lines. This specifies all but one coordinate of $u$. Each of the two sum conditions determines the last coordinate uniquely. A face meeting fewer than $t$ of the lines occurs on neither side. The two collections are disjoint and satisfy
$$
\bd\OO(C)=\bd\UU(C),\qquad \OO(C)\subseteq\T,\qquad C=C(0)\in\UU(C).
$$
Removing $\OO(C)$ and inserting $\UU(C)\sm\{C\}$ therefore decreases the coverage of each face of $C$ by one and preserves the coverage of every other face.

\subsection{Single replacements and \texorpdfstring{$(t-1)$}{(t-1)}-degrees}

Fix a face $E$ and let $C=E\cup\{y\}$ with $y\in X\sm E$. If the trade for $C$ exists as above, the choice of parameter $-1$ at $y$ and zero at every point of $E$ gives a block of $\OO(C)$ in which $y$ is replaced by
$$
y-\sigma(C)=-\sigma(E).
$$
If $E\in\LL$, this last point is either outside $X$ or already in $E$. In either case the proposed removal is impossible. If $E\notin\LL$, all valid choices of $y$ require the removal of the same zero-sum block through $E$.

In Section~\ref{sec:trades} we cancel the negative terms involving a single replacement. Each remaining negative term retains at most $k-2=s$ points of the original block. To compare the blocks to be removed at two different copies, we shall need to count the copies containing a prescribed set of these original points.

Let $D$ be an integral decomposition of $\LL$ and put
$$
\Delta_s(D)=\max_{S\in\binom Xs}\sum_{B\supseteq S}|D_B|.
$$
For a set $A$ of $l\leq s$ points, sum the absolute weights through all $s$-sets containing $A$. Each copy of a block through $A$ is counted $\binom{k-l}{s-l}$ times. Thus
$$
\sum_{B\supseteq A}|D_B|\leq
\frac{\binom{n-l}{s-l}}{\binom{k-l}{s-l}}\,\Delta_s(D).
$$
In the proof of Lemma~\ref{collision} we apply the same counting argument to the positive and negative copies separately to estimate the probability of a repeated removal. We shall first construct $D$ with $\Delta_s(D)=O_t(R\log R)$.

\section{Integral decompositions}\label{sec:prelim}

The equation $\bd D=\LL$ has an integral solution whenever $n$ is admissible and $n\geq2t+1$. The proof on exactly $2t+1$ points also gives a useful way of handling $w$ copies of a single face.

\subsection{Divisibility and integral preimages}

For a subset $B$ of a finite set $Y$ let $\delta_B$ denote the unit vector at $B$ on $\binom Y{|B|}$. The \emph{boundary} of an $r$-set $B$ is the sum of the unit vectors obtained by deleting one point of $B$ in all possible ways,
$$
\bd\delta_B=\sum_{x\in B}\delta_{B\sm\{x\}}.
$$
Extend $\bd$ linearly to vectors of integer or rational weights. Thus on $k$-sets this map gives the total weights on faces used in Section~\ref{sec:sketch}. A vector $U$ satisfying $\bd U=W$ is called a preimage of $W$. An integral vector with zero boundary is a \emph{null design}.

For a vector $W$ on $\binom Yr$ and $J\subseteq Y$ put $W[J]=\sum_{E\supseteq J}W_E$. Each $(r+1)$-set through $J$ contains exactly $r+1-|J|$ of its $r$-subsets through $J$. Consequently
$$
W=\bd U\quad\Longrightarrow\quad W[J]=(r+1-|J|)U[J]\qquad(|J|\leq r).
$$
We call an integral vector $W$ \emph{divisible} if $(r+1-|J|)\mid W[J]$ for every $J$ with $|J|\leq r$. For the all-one vector on faces these conditions are precisely~\eqref{divisibility} with $k=t+1$.

\begin{Lemma}\label{admissible-equiv}
Let $t$ and $n$ be integers with $1\leq t<n$ and put $w=\lcm(1,\ldots,t+1)$. Then $n$ is admissible for $(t,t+1)$ if and only if $\gcd(n-t,w)=1$.
\end{Lemma}

\begin{proof}
Put $d=n-t$ and let $X$ be an $n$-set. For $J\subseteq X$ with $|J|\leq t$ put $j=t+1-|J|$. Since $\one[J]=\binom{d+j-1}{j-1}$, admissibility amounts to $j\mid\binom{d+j-1}{j-1}$ for $1\leq j\leq t+1$. If a prime $p\leq t+1$ divides $d$, then
$$
\binom{d+p-1}{p-1}=\prod_{a=1}^{p-1}\frac{d+a}{a}\equiv1\pmod p,
$$
so the condition fails for $j=p$. Conversely, if $\gcd(d,w)=1$, then $\gcd(d,j)=1$ for each such $j$. The required divisibility follows from $d\binom{d+j-1}{j-1}=j\binom{d+j-1}{j}$.
\end{proof}

The following criterion for an integral preimage is the case of consecutive subset sizes in Wilson's theorem~\cite{Wilson73,Wilson90}. Graver and Jurkat~\cite{GJ} obtained the criterion independently for constant vectors. For the rank and inverse of the inclusion matrix see Gottlieb~\cite{Gottlieb} and Bapat~\cite{Bapat}.

\begin{Lemma}\label{inv}
Let $r\geq0$ and let $Y$ be a set of size at least $2r+1$. A vector $W\in\Z^{\binom Yr}$ has an integral preimage under $\bd$ if and only if $W$ is divisible. If $|Y|=2r+1$, the unique rational preimage $U$ of $W$ is given by
\begin{equation}\label{square}
U_{Y\sm K} = \sum_{J\subseteq K} (-1)^{|J|}\frac{W[J]}{r+1-|J|} \qquad \Bigl(K\in\binom{Y}{r}\Bigr).
\end{equation}
\end{Lemma}

\begin{proof}
The counting identity for $W[J]$ gives necessity. Suppose first that $|Y|=2r+1$. If $W=\bd U$, the right-hand side of~\eqref{square} equals $\sum_{J\subseteq K}(-1)^{|J|}U[J]$. By inclusion-exclusion this is the sum of the weights of the $(r+1)$-sets disjoint from $K$. There is just one such set, namely $Y\sm K$. Thus~\eqref{square} gives a left inverse of $\bd$. Since there are equally many $r$-sets and $(r+1)$-sets, the matrix is square and the left inverse is an inverse. Divisibility of $W$ makes each summand integral.

Suppose now that $W$ is divisible. We use induction on $r$ and, for fixed $r$, on $|Y|$. For $r=0$ assign the weight at the empty set to any singleton. Let $r>0$ and $|Y|>2r+1$. Fix $z\in Y$. We first meet the prescribed weights on the $r$-sets containing $z$. Deleting $z$ from these sets gives a vector $W'$ on $\binom{Y\sm\{z\}}{r-1}$ with $W'_A=W_{A\cup\{z\}}$. For $J\subseteq Y\sm\{z\}$ with $|J|\leq r-1$ the sum $W'[J]=W[J\cup\{z\}]$ is divisible by $r-|J|$. Induction on $r$ gives $W'=\bd U'$ for an integral vector $U'$.

Adjoin $z$ to the sets in $U'$ with their weights to obtain $\widetilde U$. The vector $W-\bd\widetilde U$ vanishes on the $r$-sets through $z$. Its restriction to the remaining $r$-sets is divisible since omitting zero entries does not change any of the required sums. By induction on $|Y|$ this restriction has an integral preimage on $Y\sm\{z\}$. Adding $\widetilde U$ gives an integral preimage of $W$.
\end{proof}

In particular, if $n=|X|\geq2t+1$ is admissible, then $\one$ has an integral preimage. Subtracting the incidence vector of any packing on $X$ gives an integral decomposition of its leave. The induction gives no control over the number of copies of blocks through a prescribed $s$-set.

\subsection{A local decomposition of \texorpdfstring{$w$}{w} copies of a face}

Fix a face $E$ and an $s$-set $S\subset E$. Each block through $S$ contains two faces through $S$, so $(\bd D)[S]$ is even for every integral $D$. Since $\delta_E[S]=1$, a single copy of $E$ has no integral preimage. The same counting argument for all $J\subseteq E$ shows that $a\delta_E$ is divisible precisely when each of $1,\ldots,k$ divides $a$. For $n\geq2t+1$, Lemma~\ref{inv} implies that $w$ is the least positive integer $a$ for which $a\delta_E$ has an integral preimage.

Let $Y$ be any $(2t+1)$-subset of $X$ containing $E$. The unique integral preimage of $w\delta_E$ on $Y$ gives total weight $w$ through $E$ and zero through every other face. For $B=Y\sm K$ put $i=|E\cap K|=|E\sm B|$. Only subsets $J$ of $E\cap K$ contribute in~\eqref{square}. Thus the weight at $B$ is
\begin{equation}\label{invcoef}
a_i=w\sum_{d=0}^i(-1)^d\frac{\binom id}{k-d}=\frac{(-1)^iw}{k\binom ti}.
\end{equation}
To see the last equality, expand $(x-1)^i$ in $\int_0^1x^{t-i}(x-1)^i\,dx$. This gives the sum in~\eqref{invcoef} without the factor $w$. Integrating by parts $i$ times gives $(-1)^i(t-i)!i!/(t+1)!$. Since $w$ is the least positive multiplier for which all the weights in~\eqref{invcoef} are integral, we also recover Farhi's identity $\lcm_{0\leq i\leq t}\{k\binom ti\}=w$~\cite{Farhi}. For related uses of local inverses see Kuperberg, Lovett and Peled~\cite{KLP} and Keevash~\cite{Kshort}.

The choice of $Y\sm E$ is free. We shall use this freedom to distribute the blocks through different $s$-sets. For example, if $n\geq3t+2$, two copies of $w\delta_E$ may be decomposed on two sets meeting only in $E$. Since $|E|<k$, the resulting lists of blocks are then disjoint.

We can therefore construct $D$ in two stages. First find an integral vector $D'$ with $\bd D'\equiv\LL\pmod w$. Then for each face $E$ use~\eqref{invcoef} with the sign and multiplicity given by $(\LL-\bd D')_E/w$. Denote the sum of these last block vectors by $D_2$. We have $\bd(D'+D_2)=\LL$. To bound $\Delta_s(D'+D_2)$ we must control both the absolute weights of the blocks through each $s$-set in $D'$ and the number of corrections contributing at that set.

\section{A decomposition of the leave modulo \texorpdfstring{$w$}{w}}\label{sec:modular}

We seek $D'=D_0+D_1$ with $\bd D'\equiv\LL\pmod w$. We shall use $D_0$ to adjust the weights on the faces so that we can form $D_1$ by adjoining points to groups of faces.

Consider a collection of faces with integer weights and let $z$ be a point of $X$ outside their union. For each face $E$ in the collection we give the block $E\cup\{z\}$ the weight of $E$. Each face avoiding $z$ retains its original weight. For each $s$-set $S$ disjoint from $z$, the weight through $S\cup\{z\}$ is the sum of the weights of the faces through $S$. If all these sums vanish modulo $w$, the blocks give the prescribed face weights modulo $w$.

\subsection{Face profiles and auxiliary points}\label{sec:aux}

Following Graham, Li and Li~\cite{GLL}, represent the unit vector $\delta_E$ by the monomial $x_E=\prod_{v\in E}x_v$ in indeterminates $x_v$, $v\in X$. Each point occurs at most once in a set, so these monomials are square-free. Differentiating with respect to $x_v$ deletes $v$ from the sets containing it and gives zero on the other sets. Thus $\bd=\sum_{v\in X}\partial/\partial x_v$. For a face vector $F$ and a point $z$ outside all faces of nonzero weight in $F$, the product rule gives
$$
\bd(x_zF)=F+x_z\bd F.
$$
In particular, if $\bd F\equiv0\pmod w$ then adjoining $z$ gives a preimage of $F$ modulo $w$. All congruences between vectors are entrywise.

The faces of nonzero weight in $F$ may together cover $X$. Moreover, if we use a common point $z$, then for each $(t-2)$-subset $T$ of $X\sm\{z\}$ the sum of the absolute weights of the blocks through $T\cup\{z\}$ is $\sum_{E\supseteq T}|F_E|$. To distribute these weights among different $(t-1)$-subsets, we divide the faces into groups and choose an auxiliary point for each group.

Partition $X$ into \emph{fine cells} and group these into \emph{coarse cells}. Denote by $i(v)$ the fine label of $v$ and by $m(i)$ the coarse label of fine cell $i$. The \emph{profile} of a set is the multiset of its fine labels. Write $W_\beta$ for the part of a face vector $W$ with profile $\beta$. To distinguish the possible deletions put
$$
\bd_i=\sum_{i(v)=i}\frac{\partial}{\partial x_v},\qquad
\bd_l^c=\sum_{m(i)=l}\bd_i.
$$
For a label $i$ in $\beta$ write $\beta-i$ for the multiset obtained by removing one copy of $i$. Similarly $\alpha+i$ denotes the result of adding one copy of $i$ to $\alpha$. Every term of $\bd_i W_\beta$ has profile $\beta-i$. If two points of a face have label $i$, both deletions contribute.

Adjoining $z_\beta$ to the faces of profile $\beta$ gives an excess $x_{z_\beta}\sum_i\bd_i W_\beta$. To cancel the part arising from deletions in cell $i$, we first subtract $x_y\bd_i W_\beta$ from $W_\beta$ for a suitable point $y$. The boundary of the subtracted term is
$$
\bd_i W_\beta+x_y\bd(\bd_i W_\beta).
$$
The first term is the required contribution. For the second to vanish modulo $w$ it suffices that $\bd_{i'}\bd_iW_\beta\equiv0\pmod w$ for every fine label $i'$. We must also ensure that the terms subtracted from the different $W_\beta$ cancel in the sum over $\beta$.

For this purpose we use a common point $y$ whenever the remaining profile $\alpha=\beta-i$ and the coarse label $l=m(i)$ agree. For example, if $m(i)=m(i')$, a deletion from profile $\alpha+i$ can cancel a deletion from profile $\alpha+i'$. For fixed $\alpha$ and $l$ we need only the sum of the deletions over the fine cells in coarse cell $l$. This leads to the two conditions
\begin{equation}\label{conditions}
\bd_{i'}\bd_i W\equiv0\pmod w\quad\text{for all }i,i',\qquad
\bd_l^c W\equiv0\pmod w\quad\text{for all }l.
\end{equation}
Write $\supp\beta$ for the set of distinct labels in $\beta$. For each $s$-element multiset $\alpha$ of fine labels and each coarse label $l$, choose $y_{\alpha,l}\in X$ outside the fine cells of $\alpha$ and outside coarse cell $l$. For each profile $\beta$ of size $t$, choose $z_\beta\in X$ outside the fine cells of $\beta$ and distinct from all $y_{\beta-i,m(i)}$ with $i\in\supp\beta$. In products we use the same symbols for these points and their indeterminates. Put
\begin{equation}\label{cone}
D_1 = \sum_\beta z_\beta H_\beta, \qquad H_\beta = W_\beta - \sum_{i\in\supp\beta} y_{\beta-i,m(i)}\,\bd_i W_\beta.
\end{equation}
The restrictions on the points ensure that all monomials are square-free. We choose the cells and the points in Section~\ref{sec:sparse}.

\begin{Lemma}\label{cone-identity}
If $W$ satisfies~\eqref{conditions}, then $\bd D_1\equiv W\pmod w$ for every choice of the auxiliary points in~\eqref{cone} satisfying the stated restrictions.
\end{Lemma}

\begin{proof}
For fixed $i,i'$ the profile after the two deletions determines the original profile by putting back $i$ and $i'$. This holds also for $i=i'$. Consequently the first congruence in~\eqref{conditions} holds separately for each $W_\beta$. Summing over $i'$ gives $\bd(\bd_iW_\beta)\equiv0\pmod w$. By the product rule,
$$
\bd H_\beta\equiv\bd W_\beta-\sum_i\bd_iW_\beta=0\pmod w.
$$
It follows that $\bd D_1\equiv\sum_\beta H_\beta\pmod w$.

For fixed $\alpha,l$ the terms subtracted in $\sum_\beta H_\beta$ using $y_{\alpha,l}$ have sum
$$
y_{\alpha,l}\sum_{m(i)=l}\bd_iW_{\alpha+i}.
$$
The inner sum is the part of $\bd_l^c W$ of profile $\alpha$. By the second congruence in~\eqref{conditions} this sum is zero modulo $w$. It follows that $\sum_\beta H_\beta\equiv W\pmod w$.
\end{proof}

\subsection{Bases of products of differences}\label{sec:null-basis}

We now seek $D_0$ such that $\LL-\bd D_0$ satisfies~\eqref{conditions}. In adjusting the weights we shall need to change a point of a block without changing its fine label. Replacing $a$ by $b$ is expressed by the difference $x_b-x_a$. If $a$ and $b$ belong to the same fine cell, every $\bd_i$ annihilates this difference.

Products of differences give integral bases for null designs~\cite[Theorem~4]{GLL}. We order the points of each fine cell and choose a basis in which the two endpoints of every difference are close in this order. We can then use the same additional points for many products in Section~\ref{sec:representatives}. The construction uses the indexing of Frankl and Graham~\cite{FG} (see also~\cite[Lemmas~5 and~6]{Filmus}) and the matching of Greene and Kleitman~\cite{GK}. Write $[u]=\{1,\ldots,u\}$.

\begin{Lemma}\label{short}
Let $j\geq0$ and let a linearly ordered cell have $u\geq2j$ points. On the square-free homogeneous polynomials of degree $j$ with integer coefficients, the kernel of the cell derivative has a $\Z$-basis consisting of products of $j$ differences. In each product the $2j$ endpoints are distinct and the positions of the two endpoints of any difference differ by less than $2j$.
\end{Lemma}

\begin{proof}
For $j=0$ take the basis $\{1\}$. Let $j>0$ and identify the cell with $[u]$. Take a $j$-set $\{b_1,\ldots,b_j\}$ with $b_1<\cdots<b_j$ and $b_i\geq2i$. In order of increasing $i$, pair $b_i$ with the largest unused $a_i<b_i$ outside this set. Since at most $2i-2$ of the $b_i-1$ earlier positions have been paired, such an $a_i$ exists.

By the choice of $a_i$ each intervening position belongs to an earlier pair. If an earlier right endpoint lies between $a_i$ and $b_i$, its partner must be larger than $a_i$ since $a_i$ was still available. Thus all intervening positions are paired within the interval. There are at most $j-1$ such pairs, so $b_i-a_i<2j$.

Each product $\prod_{i=1}^j(x_{b_i}-x_{a_i})$ lies in the kernel. Order monomials by declaring the larger of two to be the one containing the largest position at which they differ. The leading monomial of the product is $x_{\{b_1,\ldots,b_j\}}$ with coefficient one. Distinct sets of right endpoints therefore give linearly independent products.

There are $\binom uj-\binom u{j-1}$ possible sets of right endpoints. To see this, take a $j$-set violating $b_i\geq2i$ and interchange chosen and unchosen positions up to the first prefix with more chosen than unchosen positions. This gives a $(j-1)$-set. The inverse uses the first prefix with more unchosen than chosen positions, which exists since $u\geq2j$.

The cell derivative is onto over $\Q$ by Lemma~\ref{inv} with $r=j-1$, since multiplying an integral target by $\lcm(1,\ldots,j)$ makes it divisible. The dimension of the rational kernel is $\binom uj-\binom u{j-1}$, so the products form a basis over $\Q$. In the expansion of an integral element of the kernel the largest monomial determines the coefficient of the product with this leading monomial. Subtracting that multiple and continuing in decreasing order gives integral coefficients throughout.
\end{proof}

Prescribe the degree in each fine cell and suppose the size of each cell is at least twice its prescribed degree. Products of the corresponding basis elements in the individual cells form a $\Z$-basis for the common kernel of all the $\bd_i$ in these degrees. Indeed, expand first in one cell, treating the variables in the other cells as coefficients. Uniqueness of the expansion implies that each coefficient is annihilated by the derivatives in the remaining cells. Repeating the argument gives the assertion.

For a homogeneous polynomial in the common kernel we can first collect the terms with the same degree in each cell. For fixed $i$ the operator $\bd_i$ lowers the degree in cell $i$ by one and preserves all other cell degrees. Hence terms with different sequences of cell degrees cannot cancel under $\bd_i$. Each part belongs to the common kernel and can be expanded separately whenever the cell sizes satisfy the preceding bounds.

\subsection{The construction of \texorpdfstring{$D_0$}{D0}}\label{sec:elim-mod-w}

Consider a second derivative $\bd_{i'}\bd_i P$ of a face vector $P$. To expand it in the basis of Section~\ref{sec:null-basis} we need $\bd_{i''}\bd_{i'}\bd_i P=0$ for every fine label $i''$. Applying the same argument to the third derivatives leads to deletions of four points, and so on. We shall therefore record all the deletions at once, starting with the deletion of all $t$ points.

For each fine label $i$ introduce an indeterminate $\xi_i$. Write $\Phi(P)$ for the result of substituting $x_v+\xi_{i(v)}$ for each $x_v$ in $P$. In expanding $\Phi(x_E)$ we either retain $v$ or record only its label. Write $\Phi(P)=\sum_{j=0}^tP_j$, where $P_j$ consists of the terms retaining exactly $j$ points. For example, when $t=4$ the monomial $x_a x_b \xi_i \xi_{i'}$ records the pair $\{a,b\}$ left after deleting two points with labels $i,i'$.

The terms retaining $t-2$ points record the two deletions in~\eqref{conditions}. For $i\ne i'$ the coefficient of $\xi_i\xi_{i'}$ in $P_{t-2}$ is $\bd_{i'}\bd_iP$. Twice the coefficient of $\xi_i^2$ is $\bd_i^2P$ since two points of the same cell can be deleted in either order. For a single deletion we need only the coarse label. If we identify the variables of the fine cells within each coarse cell in $P_s$, the coefficient of the variable for cell $l$ becomes $\bd_l^cP$.

Differentiating the substitution and comparing terms of $x$-degree $j-1$ gives
\begin{equation}\label{chain-fine}
\bd_i\Phi(P)=\Phi(\bd_iP)=\frac{\partial\Phi(P)}{\partial \xi_i},\qquad
\bd_i P_j=\frac{\partial P_{j-1}}{\partial \xi_i}\quad(P_{-1}=0).
\end{equation}
Once $P_{j-1}=0$, every $\bd_i$ annihilates $P_j$. We may then express the coefficient of each label monomial as an integral linear combination of the basis products in Section~\ref{sec:null-basis}. We therefore eliminate $P_0,P_1,\ldots,P_{t-2}$ in order. Once $P_{t-2}=0$, we identify the fine labels in each coarse cell in $P_s$. Since this identification affects only the label variables, we still have $\bd_i P_s=0$ for each fine label $i$.

We now describe the weighted blocks used at step $j$. Order the fine labels and the coarse labels separately. Use fine labels for $j<s$ and coarse labels for $j=s$. In either ordering we can take the first label variable $\xi_0$ and the differences of consecutive label variables as new variables. The change of variables and its inverse have integral coefficients since each original variable is $\xi_0$ plus a sum of signed consecutive differences. A further advantage of using consecutive pairs is that any given label occurs in at most two pairs. We use this fact to count the choices of representatives in Lemma~\ref{density}.

For $0\leq j\leq s$ take a basis product $G$ of degree $j$ over the fine cells, with $G=1$ for $j=0$. Choose a multiset of $e$ consecutive pairs of labels in the appropriate ordering, where $0\leq e\leq t-j$. For the $\nu$-th pair choose representatives $a_\nu,b_\nu$ in the indicated cells in the order of the labels. Choose $k-j-e$ further points $v_\nu$ in $X$. The corresponding \emph{column of grade $j$} is
\begin{equation}\label{column}
G \prod_{\nu=1}^e (x_{a_\nu}-x_{b_\nu}) \prod_{\nu=1}^{k-j-e} x_{v_\nu}.
\end{equation}
All $k+j+e$ points, including the endpoints in $G$, must be distinct. Take one column for each $G$ and each multiset of consecutive pairs. Different columns may use the same points.

The two endpoints of each difference in $G$ have the same fine label, so $\Phi(G)=G$. Consequently every term in the substituted boundary of~\eqref{column} retains at least $j$ points. The $e$ differences between points of different cells supply the prescribed label differences when we take their label parts. Since $\bd$ annihilates all the differences, only the $k-j-e$ single factors $x_{v_\nu}$ can be deleted. At $j=s$ the use of coarse labels in~\eqref{conditions} allows us to choose the representatives from whole coarse cells. Since $e\leq t-s=1$ at this step, we have at most one pair of labels.

For example, let $t=4$ and $j=e=1$. Take $G=x_b-x_a$ with $a,b$ in one fine cell. The column
$$
(x_b-x_a)(x_{a_1}-x_{b_1})x_{v_1}x_{v_2}x_{v_3}
$$
gives four blocks. The two containing $\{b,a_1\}$ or $\{a,b_1\}$ have weight $1$ and the others have weight $-1$. Let $i,i'$ be the labels of $a_1,b_1$. In the boundary we can delete any one of the three single factors. For each deletion the part retaining one point and involving just one label difference is $(x_b-x_a)(\xi_i-\xi_{i'})\xi_0^2$. Its coefficient in the sum is $3$ whatever the choice of $v_1,v_2,v_3$. To eliminate a term of this form by an integral multiple of the column boundary we must show that its coefficient is divisible by $3$.

\begin{Lemma}\label{projected}
Let $\LL$ be the leave of a packing of $(t+1)$-sets on a set $X$ of admissible order for $(t,t+1)$. Suppose each fine cell has size at least $2(t+1)$. For any grouping into coarse cells and any choice of distinct points within each column~\eqref{column}, there is an integral linear combination $D'_0$ of the columns such that all the derivatives in~\eqref{conditions} vanish over the integers for $W'=\LL-\bd D'_0$.
\end{Lemma}

\begin{proof}
Starting with $P=\LL$, subtract integral multiples of column boundaries. At every stage $P=\bd U$ for some integral $U$. Indeed, Lemma~\ref{inv} gives an integral preimage of $\one$ from which we subtract the given packing and all columns used so far with their coefficients.

We eliminate $P_0,\ldots,P_{t-2}$ in order and then eliminate $P_s$ after identifying the fine labels within each coarse cell. Suppose we have reached grade $j$. Then $P_{j'}=0$ for $j'<j$. By~\eqref{chain-fine} each $\bd_i$ annihilates $P_j$. At $j=s$ this holds both before and after the identification of labels.

Consider a column~\eqref{column} of grade $j$ with pairs of labels $(i_\nu,i'_\nu)$. Apply $\Phi$ to its boundary. To retain exactly $j$ points we must take the label part of each remaining factor outside $G$. Each pair contributes $\xi_{i_\nu}-\xi_{i'_\nu}$ and each remaining single factor contributes $\xi_0$ plus a sum of label differences. Taking $\xi_0$ from all these single factors and summing over the $k-j-e$ possible deletions gives
$$
(k-j-e)\,G\prod_{\nu=1}^e(\xi_{i_\nu}-\xi_{i'_\nu})\,\xi_0^{t-j-e}.
$$
Every other term retains more than $j$ points or has more than $e$ label differences at grade $j$. In particular the displayed term depends only on $G$ and the multiset of label pairs. We may choose the representatives $a_\nu,b_\nu$ and the single points $v_\nu$ before computing the coefficients of the columns.

Since $k-j-e$ need not be invertible modulo $w$, we show that the coefficient to be eliminated is an integral multiple of $k-j-e$. Write $\widetilde P,\widetilde U$ for the substituted polynomials in the new label variables, identifying the fine labels within each coarse cell first if $j=s$. By~\eqref{chain-fine} applying $\bd$ before substitution amounts to summing the label derivatives afterwards. When variables are identified, differentiation with respect to their common variable adds the corresponding derivatives. The sum of the label derivatives sends $\xi_0$ to one and every consecutive difference to zero. In the new variables it is therefore differentiation with respect to $\xi_0$ with the differences held fixed. Since $P=\bd U$, we have
$$
\widetilde P=\frac{\partial\widetilde U}{\partial \xi_0},
\qquad
[\xi_0^u]\widetilde P=(u+1)[\xi_0^{u+1}]\widetilde U.
$$
Here $[\xi_0^u]$ denotes coefficient extraction. For a label monomial with $e$ differences at grade $j$ we have $u=t-j-e$ and $u+1=k-j-e$. Its coefficient, a polynomial in the $x$-variables, is therefore divisible by $k-j-e$ over the integers. Since each $\bd_i$ annihilates $P_j$ and acts only on the $x$-variables, it also annihilates this coefficient and its quotient by $k-j-e$. By Lemma~\ref{short} and the subsequent basis construction the quotient is an integral linear combination of the products $G$.

Subtract the corresponding combination of column boundaries. At each grade we proceed in increasing order of $e$. The form of the displayed term shows that each subtraction leaves all lower grades and the coefficients already eliminated at grade $j$ unchanged. In particular the columns of grade $s$ leave $P_{t-2}$ zero even before the fine labels are identified. At the end $P_{t-2}=0$ and the polynomial obtained from $P_s$ by identifying the fine labels within each coarse cell is zero. The interpretation of their coefficients proves the assertion.
\end{proof}

To construct $D_0$ it suffices to solve a system of congruences. Let $Q$ be the matrix of columns~\eqref{column} and let $\mathsf L$ send a face vector to the list of derivatives in~\eqref{conditions}. Lemma~\ref{projected} guarantees a solution of
$$
M\mathbf a\equiv\mathbf c\pmod w,\qquad M=\mathsf L\bd Q,\qquad \mathbf c=\mathsf L\LL.
$$
We give the computation in Appendix~\ref{app:parameters}. Reduce $Q\mathbf a$ entrywise modulo $w$ to the interval $(-w/2,w/2]$ to obtain $D_0$. Reduce $\LL-\bd D_0$ in the same way to obtain $W$. By Lemma~\ref{cone-identity},
$$
\bd(D_0+D_1)\equiv\LL\pmod w.
$$
Each weight in $D_0$ has absolute value at most $w/2$. A prescribed $s$-set may still occur in many different blocks of $D_0$. Since Lemma~\ref{projected} holds for every choice of representatives, we can limit the number of such blocks before we solve the congruences.

\section{A sparse integral decomposition of the leave}\label{sec:sparse}

Recall that $s=t-1$ and $k=t+1$. Two blocks of weights $1$ and $-1$ containing the same $s$-set contribute zero to the sum of the weights through that set. Both blocks still enter the pairing in Section~\ref{sec:trades}. We therefore count all copies, even those with negative sign. For a vector $F$ of integer weights on $r$-sets, call each of the $|F_B|$ copies of $B$ a \emph{signed occurrence} with sign $\sgn(F_B)$. For $r\geq s$ the \emph{absolute degree} at $S$ and the maximum absolute degree are
$$
d_S(F)=\sum_{B\supseteq S}|F_B|\quad\Bigl(S\in\textstyle\binom Xs\Bigr),\qquad
\Delta_s(F)=\max_{S\in\binom Xs}d_S(F).
$$
We use these definitions for both faces and blocks. When adding vectors we obtain an upper bound on each absolute degree by counting all occurrences before cancellation.

In this section we assume
\begin{equation}\label{sizes}
\ell\geq 2t+8,\qquad \ell\geq17\ \text{if }t=4,\qquad \ell\geq20\ \text{if }t=5.
\end{equation}
We keep explicit bounds to determine how large $\ell$ must be for the exchanges. The two terms in $C_t$ come from the last two grades of columns in Lemma~\ref{density}. We shall bound $\Delta_s(D_0+D_1)$ by $A_{t,\ell}wR$ and then estimate the increase in degree when we correct the remaining face weights. Put
\begin{align*}
C_t&=4t(t-1)^2+2t^2,\\
A_{t,\ell}&=\Bigl(\frac{3C_t}{5}+2\Bigr)\Bigl(\frac{5t+1}{2}+\frac{9\ell(t-1)}{2}+\frac{15(t-1)(2t-1)}8\Bigr).
\end{align*}

\begin{Proposition}\label{sparse}
Let $t\geq4$ and let $\ell$ satisfy~\eqref{sizes}. Put $R=3^\ell$ and $w=\lcm(1,\ldots,t+1)$. Let $H$ be an $h$-subset of $\FF_R^3$ with $h\leq w-t$ and $R^3-h$ admissible for $(t,t+1)$. For the leave $\LL$ of the zero-sum packing on $X=\FF_R^3\sm H$ one can deterministically construct $D\in\Z^{\binom X{t+1}}$ such that
\begin{equation}\label{degreebound}
\bd D=\LL,\qquad \Delta_{t-1}(D)\leq D_*:=2.12\cdot2^t A_{t,\ell}wR.
\end{equation}
\end{Proposition}

\subsection{A partition into parabolas and three face counts}\label{sec:parabolic}

Fix an $s$-set $S$ and consider a block through $S$ in~\eqref{cone}. We obtain the block from a face $E$ by adjoining $z_\beta$, possibly after replacing a point of $E$ by $y_{\alpha,l}$. If neither auxiliary point lies in $S$, we know $t-1$ points of $E$. If just one lies in $S$, two points of $E$ are missing. We shall need the fine label of one and the coarse label of the other. If both lie in $S$, the profile $\beta$ gives the fine labels of all three missing points.

This leads to three counts for a face vector $F$. We call each count with its prescribed data a \emph{test}. In all three tests a face $E$ has weight $|F_E|$.
\begin{enumerate}
\item[(i)] For a fixed $s$-set $S$, count the faces containing $S$. This gives $d_S(F)$.
\item[(ii)] Fix a $(t-2)$-set $T$, a fine cell and a coarse cell. Count the ordered pairs $(a,b)$ of distinct points outside $T$ with $a$ in the fine cell and $b$ in the coarse cell. Give $(a,b)$ weight $|F_{T\cup\{a,b\}}|$. Both orders count if both qualify.
\item[(iii)] Fix a $(t-3)$-set $T$ and a multiset of three fine labels. Sum $|F_E|$ over all faces $E$ containing $T$ for which $E\sm T$ has the prescribed labels. Each face occurs once even if some labels coincide.
\end{enumerate}

We need a bound of order $R$ for test~(iii) on the leave when $t$ is fixed. If the fine cells are parallel lines, the count can be quadratic in $R$. For example, take $t=4$, $H=\varnothing$ and $\ell\equiv1\pmod4$ with $\ell\geq17$. Since $\gcd(27^\ell-4,60)=1$, the order is admissible. Take $T$ to consist of the origin and prescribe the lines $\{(x,b,0):x\in\FF_R\}$ for $b=0,1,-1$. The $R(R-1)$ distinct faces
$$
\{(0,0,0),(x,0,0),(y,1,0),(-x-y,-1,0)\},
\qquad x\in\FF_R\sm\{0\},\quad y\in\FF_R,
$$
all have sum zero. Their only possible completion point is the origin, which they already contain.

In this example the sum of the three missing points gives only one equation in their first coordinates. To obtain a second equation we take the second coordinate on each fine cell to be a quadratic function of the first. For $a,l\in\FF_R$ put
$$
F_{a,l}=\{(x,x^2+a,l):x\in\FF_R\}\cap X,\qquad
G_l=\bigcup_{a\in\FF_R} F_{a,l}.
$$
The fine label of $(x,y,l)$ is $(y-x^2,l)$ and its coarse label is $l$. Each fine cell has between $R-h$ and $R$ points and each coarse cell between $R^2-h$ and $R^2$ points. Since $w<3^{t+1}$ by Hanson~\cite[Theorem~1]{Hanson}, condition~\eqref{sizes} gives $R-h\geq2k$.

Once we know the fine labels of two points and their sum, there are at most two possibilities for the ordered pair. Indeed, if their first coordinates are $x,y$, we know both $x+y$ and $x^2+y^2$. We therefore know $xy$ from $2xy=(x+y)^2-(x^2+y^2)$. The two coordinates are the roots of a prescribed quadratic. This is the Sidon property of the parabola in odd characteristic~\cite[Example~1]{Cilleruelo}.

\begin{Lemma}\label{leave-tests}
For this partition, every test of type~(i) on $\LL$ is at most $w$, every test of type~(ii) is at most $wR$ and every test of type~(iii) is at most $2wR$.
\end{Lemma}

\begin{proof}
Lemma~\ref{leave-props} gives the first bound. In test~(ii) choose the point in the fine cell in at most $R$ ways and apply the first bound.

For test~(iii) fix an ordering of the three labels. Counting ordered triples of points with these labels counts each face at least once. By Lemma~\ref{leave-props} either $\sigma(E)+z=0$ for some $z\in H$ or $\sigma(E)+v=0$ for some $v\in E$. Specifying $z$ or the position of $v$ gives at most $h+t$ equations. In each equation at least two of the three unknown points have coefficient one. Choose the third in at most $R$ ways. The other two now have prescribed sum and prescribed fine labels, so there are at most two choices for the pair. The count is at most $2(h+t)R\leq2wR$.
\end{proof}

\subsection{The method of conditional expectations}

We shall choose points in the columns, then the points $z_\beta$ in~\eqref{cone} and finally the extra points in~\eqref{invcoef}. For any one test we can estimate the average count by choosing the points uniformly from their permitted sets at each draw. We need a single choice of the points for which \emph{all} tests have small counts. The following form of the method of conditional expectations~\cite{Raghavan} gives a deterministic rule. In the lemma $Y_{i,j}$ is the contribution of choice $i$ to test $j$. The parameter $B$ bounds what a single choice can contribute, while $\mu_j$ bounds the average of the entire count. We use natural logarithms.

\begin{Lemma}\label{averaging}
Let $L\geq1$ be an integer. Consider finitely many independent choices indexed by $i$, each with finitely many outcomes. For each $j\in[L]$ let $Y_{i,j}\in[0,B]$ be a function of the $i$-th choice alone, where $B>0$. If $\sum_i\E Y_{i,j}\leq\mu_j$ for each $j$, then for any positive rational $\gamma$ we can make the choices deterministically so that
\begin{equation}\label{potential}
\sum_i Y_{i,j} \leq \frac{\gamma\mu_j + B\log L}{\log(1+\gamma)} \qquad (1\leq j\leq L).
\end{equation}
\end{Lemma}

\begin{proof}
Give each test $j$ an initial weight $P_j=1$. At step $i$ an outcome $a$ adds $Y_{i,j}(a)$ to the count for test $j$. We increase the weight of a test if this contribution exceeds its average and decrease it if the contribution is below average. To keep the sum of the weights from increasing, choose the first outcome $a$ minimising
\begin{equation}\label{estimator}
\Phi_i(a) = \sum_{j=1}^L P_j \frac{1+\gamma Y_{i,j}(a)/B}{1+\gamma\E Y_{i,j}/B}.
\end{equation}
Replace $P_j$ by the $j$-th summand. By independence the average of each multiplying factor over the outcomes at step $i$ is one, whatever the preceding choices. The minimum of $\Phi_i$ is at most its average $\sum_j P_j$. The final sum of the weights is therefore at most $L$ and in particular $P_j\leq L$ for each $j$.

By concavity of the logarithm, $\log(1+\gamma x)\geq x\log(1+\gamma)$ for $0\leq x\leq1$. Taking logarithms in the product for $P_j$ gives
\begin{align*}
\frac{\log(1+\gamma)}{B}\sum_i Y_{i,j} &\leq \sum_i \log\Bigl(1+\frac{\gamma Y_{i,j}}{B}\Bigr) \\
&\leq \log L + \sum_i \log\Bigl(1+\frac{\gamma\E Y_{i,j}}{B}\Bigr) \leq \log L + \frac{\gamma\mu_j}{B},
\end{align*}
which proves~\eqref{potential}. For rational probabilities, scores and $B$, the minimisation in~\eqref{estimator} uses only rational arithmetic.
\end{proof}

\subsection{Common representatives for the columns}\label{sec:representatives}

A block used in many columns still has weight of absolute value at most $w/2$ after reduction modulo $w$. Using the same representatives for several columns can thus reduce the number of different blocks we need to count. We group together products $G$ whose differences lie in the same short intervals of the ordered fine cells. Representatives chosen outside these intervals will work for the entire group.

Fix a grade $1\leq j\leq s$ and put $L_j=2j(j+1)$. For each $a\in\{0,\ldots,j\}$ cut every ordered fine cell after the positions congruent to $2ja$ modulo $L_j$. We call $a$ a shift. The resulting intervals have length $L_j$ except possibly the first and last. The cut positions for all shifts together are spaced $2j$ apart. By Lemma~\ref{short} the positions of the endpoints of any difference in $G$ differ by less than $2j$. At most one shift separates these endpoints. The $j$ differences exclude at most $j$ of the $j+1$ shifts, so we can assign $G$ to the first shift that separates none of its pairs.

For this shift each difference lies in one interval. Group together the products $G$ with the same shift and the same multiset of $j$ intervals, distinguishing intervals in different cells. At grade zero there is just one group consisting of $G=1$. For each group and each multiset of $e$ consecutive label pairs, choose a common tuple
$$
(a_1,b_1,\ldots,a_e,b_e,v_1,\ldots,v_{k-j-e})
$$
for~\eqref{column}. All points in the tuple must be distinct and outside the group's intervals. We refer to the selection of one such tuple as a \emph{choice}.

To estimate the multiplicities below we make the choices independently. Within a tuple choose the $2e$ representatives in order, each uniformly from the remaining points of its prescribed cell. Then choose the $k-j-e$ single points in order, each uniformly from the remaining points of $X$. Throughout, exclude the points in the intervals of the group and all points already chosen for the tuple.

For each choice make two lists, omitting repetitions within each list.
\begin{enumerate}
\item[(a)] List all blocks obtained by taking $j$ points with the prescribed multiset of intervals, one endpoint of each of the $e$ pairs and all the single points.
\item[(b)] List the faces obtained in the same way with one single point omitted.
\end{enumerate}
List~(a) contains the support of every column using the tuple. Since $\bd$ annihilates each difference, only a single factor can be deleted in taking the boundary. List~(b) therefore contains the support of every such boundary. Define the \emph{multiplicity} of a set to be the number of choices for which it is listed. Two choices count separately even if they give the same tuple. Write $(r)_b=r(r-1)\cdots(r-b+1)$ and $(r)_0=1$.

\begin{Lemma}\label{density}
Put $C=C_t$. The expected multiplicity of a fixed face is at most $1.01\,C/R^2$. For a fixed $k$-set the expected multiplicity is at most $1.01\,kC/(NR^2)$.
\end{Lemma}

\begin{proof}
Fix an $r$-set with $r=t$ or $r=k$. A representative is chosen from a fine cell at grades $j<s$ and from a coarse cell at grade $s$. Put $B_j=R$ for $j<s$ and $B_s=R^2$. The intervals and the tuple together contain at most $sL_s+2k\leq2t^3$ points. Each representative has at least $B_j-h-2t^3$ possible values and each single point at least $N-h-2t^3$. By~\eqref{sizes},
$$
\frac{k(h+2t^3)}R\leq\frac{k(3^k+2t^3)}{3^\ell}<10^{-4}.
$$
Fix at most $k$ positions in the tuple and prescribe a value at each of them. Since the lower bounds on the numbers of choices hold for every outcome of the preceding draws, the probability of obtaining the prescribed values is at most $1.001$ times the product of the corresponding factors $1/B_j$ and $1/N$.

We count how many times the fixed $r$-set can be listed. First choose the $j$ points of the set that come from intervals. For each of the $j+1$ shifts these points determine the multiset of intervals and hence at most one group. For a face choose which single point to omit. This gives $a_{t,j,e}=k-j-e$ possibilities, whereas for a block we put $a_{k,j,e}=1$.

Assign the remaining $r-j$ points to the $e$ pairs and the unomitted single positions in at most $(r-j)!$ ways. The point assigned to a pair fixes one label. That label has at most two neighbours in the ordering. The choice of neighbour determines both the pair and the position of the assigned point in it. We have at most $2^e$ ways to complete the pairs of labels. Each assignment prescribes $e$ representatives and $r-j-e$ single points. Since $\binom rj(r-j)!=(r)_{r-j}$, the expected multiplicity is at most
$$
1.001\sum_{j=0}^s (j+1)(r)_{r-j}\sum_{e=0}^{t-j}
\frac{2^e a_{r,j,e}}{B_j^e N^{r-j-e}}.
$$

For fixed $j$ the largest term occurs for $e=t-j$. Decreasing $e$ by one replaces $2/B_j$ by $1/N$ and increases $a_{r,j,e}$ by a factor of at most two. The successive ratios are at most $B_j/N\leq1/R$. For $r=t$ the leading terms for $j=t-2$ and $j=s$, before the factor $1.001$, are
$$
\frac{4t(t-1)^2}{R^2}\quad\text{and}\quad\frac{2t^2}{R^2}.
$$
Their sum is $C/R^2$. For $r=k$ the corresponding terms are $k/N$ times as large. For $1\leq j\leq t-2$ the leading term at grade $j-1$ is at most $2t/R$ times that at grade $j$. Summing first over $e$ and then over $j$ introduces a factor of at most $1.001/((1-1/R)(1-2t/R))<1.01$, including the allowance for excluded points.
\end{proof}

In the leading term at grade $t-2$ the face specifies one endpoint of each of two pairs. Each endpoint contributes a factor $1/R$ in a fine cell. In the leading term at grade $s$ the face specifies just one endpoint. The use of coarse labels for a single deletion in~\eqref{conditions} gives a factor $1/R^2$ for this endpoint. Using a fine cell for this endpoint would multiply the term $2t^2/R^2$ by $R$.

\subsection{Bounds for \texorpdfstring{$D_0$}{D0} and \texorpdfstring{$W$}{W}}

Put $C=C_t$ and $U=(3C/5+2)wR$. We choose the tuples before solving for $D_0$. The bounds we need are
\begin{equation}\label{inputs}
\Delta_s(D_0)\leq kU/2,\qquad\text{each test of type (i), (ii) or (iii) on }W\text{ is at most }U.
\end{equation}
Apply tests~(i)--(iii) to the lists of faces, using multiplicities as weights. For the block lists sum the multiplicities through each $s$-set. There are fewer than $N^{t+2}$ tests in all. One tuple contributes at most $B=3t^9$ to each test. Indeed, the tuple and its intervals contain at most $2t^3$ points. In test~(iii) we choose an unordered triple of these points. In every other test there are at most $(2t^3)^2$ completions, including both orders in test~(ii).

In the whole point set each face test has at most $N$ completions. For test~(ii) there are at most $R\cdot R^2$ ordered pairs and for test~(iii) at most $R^3$ triples. Each block test has at most $N^2/2$ completions. Multiplying these counts by the bounds in Lemma~\ref{density} gives expected counts at most $1.01\,CR$ for faces and $1.01\,kCR/2$ for blocks.

To bound the term $B\log L$ in~\eqref{potential}, use $L<N^{t+2}$ and $N=3^{3\ell}$ to obtain
$$
\frac{B\log L}{CR}\leq\frac{9t^9\ell(t+2)\log3}{C\,3^\ell}<0.012.
$$
For $t=4,5$ substitute the lower bounds in~\eqref{sizes}. For $t\geq6$ use $C\geq3t^3$ and $\ell\geq2t+8$. The resulting bound decreases with $t$ and is less than $0.012$ at $t=6$. Since $(1.01/4+0.012)/\log(5/4)<1.2$, Lemma~\ref{averaging} with $\gamma=1/4$ gives tuples for which all face counts are at most $1.2\,CR$ and all block counts at most $1.2\,kCR/2$.

Solve the congruences in Section~\ref{sec:elim-mod-w} with these tuples. Every block in the support of $D_0$ occurs in a block list and has absolute weight at most $w/2$. This gives the first bound in~\eqref{inputs}. For a face $E$ of multiplicity $m_E$ we have
$$
|W_E|\leq\LL_E+(w/2)m_E.
$$
Indeed, for $m_E=0$ all column boundaries vanish at $E$ and $W_E=\LL_E$. For $m_E>0$ use $|W_E|\leq w/2$. The contribution of $\LL$ to any face test is at most $2wR$ by Lemma~\ref{leave-tests}. Adding $(w/2)1.2\,CR$ gives $U$, as required in~\eqref{inputs}.

\subsection{The auxiliary points in \texorpdfstring{$D_1$}{D1}}\label{sec:aux-choice}

We now know the weights of $W$. For each face $E$ of profile $\beta$ we count the following terms of $H_\beta$ in~\eqref{cone} before cancellation.
$$
 E,\qquad
 (E\sm\{v\})\cup\{y_{\beta-i(v),m(i(v))}\}\quad(v\in E).
$$
Each term has absolute weight $|W_E|$. We call the points retained from $E$ the old points of the term. Adjoining $z_\beta$ to each term gives the corresponding blocks in $D_1$.

\medskip
\noindent\emph{The choice of $y_{\alpha,l}$.}
Suppose $S$ contains $y_{\alpha,l}$ and $s-1$ old points. The fine labels of the old points give all but one member of $\alpha$. To apply test~(ii) we need the missing fine label and the coarse label $l$ of the deleted point. We choose the $y_{\alpha,l}$ so that the given old points and the value of $y_{\alpha,l}$ leave at most two possibilities for this pair of labels.

The fine labels are elements of $\FF_R^2$. To record the missing label we use the sum of the labels in $\alpha$. Put $(a,b)=-\sum_{u\in\alpha}u$, with repetitions counted, and provisionally set
$$
y_{\alpha,l}=(l,l^2+a,b).
$$
The first coordinate gives $l$ and the fine label gives $(a,b)$. Fix an $(s-1)$-multiset $\alpha_0$ and write $\alpha=\alpha_0+u$. We recover $u$ by subtracting the sum of the labels in $\alpha_0$ from $-(a,b)$. For this $\alpha_0$ the provisional assignment is therefore a bijection from the pairs $(u,l)$ onto $V$.

For this $\alpha_0$ at most $sR+R^2+h$ pairs $(u,l)$ give forbidden points. Indeed, the fine label $(a,b)$ belongs to $\alpha_0$ for at most $s-1$ choices of $u$. It equals $u$ for at most one further choice, since then $2u=-\sum_{v\in\alpha_0}v$. These restrictions exclude at most $sR$ pairs. The coarse label $b$ equals $l$ for one choice of $l$ per $u$, and at most $h$ pairs give points in $H$.

For fixed $\alpha_0$ there are $R^3=N$ pairs $(u,l)$. Since every permissible point lies outside the fine cells of $\alpha_0$, the $N$ values cannot all be distinct. We keep all permissible assignments. For each $\alpha_0$ we shall give the remaining pairs distinct points, allowing a point already used in a retained assignment.

For each remaining index $(\alpha,l)$ in turn choose the first permissible point that has not been reassigned to an index whose multiset shares an $(s-1)$-submultiset with $\alpha$. There are at most $s$ such submultisets. For each, at most $sR+R^2+h$ indices require reassignment. Including the points in $H$ and the forbidden cells, at most $(s+1)(sR+R^2+h)<N$ points are excluded at any step. For each fixed $\alpha_0$ a given point occurs at most once among the retained assignments and at most once among the new ones. This gives the required bound of two.

\medskip
\noindent\emph{Contributions with $z_\beta\notin S$.}
Fix a set $T$ of $s-1$ old points and a replacement point $y$. The profile of $T$ gives $\alpha_0$. For each of the at most two possible indices $(\alpha,l)$, test~(ii) counts the ordered pair consisting of the remaining old point and the deleted point. By~\eqref{inputs} the sum of the absolute weights of these terms is at most $2U$.

Suppose $z_\beta\notin S$. By test~(i) the unchanged faces through $S$ contribute at most $U$ in total. For a replacement retaining $S$, the point deleted must be the unique point in $E\sm S$. This gives a further $U$. If $y\in S$ is a replacement, apply the preceding $2U$ bound with $T=S\sm\{y\}$. Summing over the $s$ choices of $y$ gives the bound $(2+2s)U$ for all contributions with $z_\beta\notin S$.

\medskip
\noindent\emph{Contributions with $z_\beta\in S$.}
Choose the $z_\beta$ independently and uniformly from their permissible points. Each has at least $N-h-tR-t\geq N/1.001$ choices. For fixed $S$ we count a contribution from profile $\beta$ only if $z_\beta\in S$. In that case we sum the absolute weights of the terms of $H_\beta$ containing $S\sm\{z_\beta\}$ before cancellation.

We first bound the average of the sum over all profiles. Fix $z\in S$ and put $T=S\sm\{z\}$. Before we adjoin $z$, the contributions containing $T$ are of three kinds.
\begin{enumerate}
\item[(a)] An unchanged face containing $T$ has two points outside $T$. Summing $d_{T\cup\{u\}}(W)\leq U$ over $u\in X\sm T$ counts each such face twice, giving weight at most $NU/2$.
\item[(b)] A term retaining $T$ after a deletion can be obtained by deleting either of the two points outside $T$ in~(a). These terms have total weight at most $NU$.
\item[(c)] If $y\in T$ is the replacement point, the term retains $T\sm\{y\}$ and two further old points. For each $u\in X\sm T$ apply the bound $2U$ to the set $(T\sm\{y\})\cup\{u\}$ of old points and the prescribed point $y$. Each term is counted twice, once for each of the two further old points. This gives at most $NU$ for each $y\in T$.
\end{enumerate}
For each contribution the probability of adjoining the specified $z$ is at most $1.001/N$. Summing over $z\in S$ gives an expected total of at most
$$
\frac{1.001s}{N}\bigl(NU/2+NU+(s-1)NU\bigr)
=1.001(s^2+s/2)U.
$$

For Lemma~\ref{averaging} we also need a bound for a single profile $\beta$ and a fixed $z_\beta\in S$. The point $z_\beta$ lies outside the fine cells of $\beta$. So does each replacement point $y_{\beta-i,m(i)}$ since it avoids the fine cells of $\beta-i$ and the whole coarse cell containing $i$. The number of points of $S$ outside the fine cells of $\beta$ therefore determines which test to use.

If $z_\beta$ is the only such point, the other $t-2$ points of $S$ are old. The profile $\beta$ gives the fine labels of the two missing points of $E$. Use the first fine label and the coarse label of the second point in test~(ii). The possible faces have total absolute weight at most $U$. Each contributes once unchanged and at most twice after a deletion retaining the prescribed old points. The contribution is at most $3U$.

If there are two such points, the one other than $z_\beta$ must be the replacement point. We now know $t-3$ old points and the three missing fine labels. By test~(iii) the possible faces have total absolute weight at most $U$. Each admits at most three deletions retaining the prescribed old points. This again gives $3U$. No other case contributes.

Apply Lemma~\ref{averaging} with $B=3U$, $\gamma=8$ and $L\leq N^s$. Since $\log N=3\ell\log3$, we can choose the $z_\beta$ so that for every $S$ the sum over profiles with $z_\beta\in S$ is at most
$$
\frac{8\cdot1.001(s^2+s/2)+3s\log N}{\log9}\,U
\leq\bigl(4.5\ell s+3.75(s^2+s/2)\bigr)U.
$$
Adding the bound $(2+2s)U$ for $z_\beta\notin S$ and the bound for $D_0$ in~\eqref{inputs} gives
\begin{equation}\label{Vcap}
\Delta_s(D_0+D_1) \leq \Bigl(\frac{k}{2}+2+2s+4.5\ell s+3.75\Bigl(s^2+\frac{s}{2}\Bigr)\Bigr)U = A_{t,\ell} w R =: V_0.
\end{equation}

\subsection{The correction \texorpdfstring{$D_2$}{D2}}\label{sec:exact-corr}

Put $P=\LL-\bd(D_0+D_1)$. By the definition of $W$ and Lemma~\ref{cone-identity} every entry of $P$ is divisible by $w$. Each block through $S$ contains two faces through $S$, so Lemma~\ref{leave-props} and~\eqref{Vcap} give
$$
\Delta_s(P)\leq w+2V_0=:F_0.
$$
For each signed occurrence of a face $E$ in $P/w$, choose a $k$-subset of $X\sm E$ and adjoin it to $E$ to form a $(2t+1)$-set $Y$. Give the blocks in $Y$ the weights in~\eqref{invcoef} multiplied by the sign of the occurrence. Denote the sum of these block vectors by $D_2$. For this occurrence to contribute to the degree at $S$, all points of $S\sm E$ must be among the $k$ extra points. This compensates for the larger number of faces $E$ having a smaller intersection with $S$.

\begin{Lemma}\label{exact}
Let $P$ be an integral face vector with entries divisible by $w$ and $\Delta_s(P)\leq F_0=w+2A_{t,\ell}wR$. For the occurrences in $P/w$ one can choose the sets $Y$ deterministically so that the sum $D_2$ of the signed local inverses satisfies $\bd D_2=P$ and $\Delta_s(D_2)\leq1.027\cdot2^t F_0$.
\end{Lemma}

\begin{proof}
For each occurrence at $E$ choose $Y\sm E$ independently and uniformly from $\binom{X\sm E}k$. Fix $S\in\binom Xs$ and put $j=|S\sm E|$. We first compute the contribution of one occurrence when $S\subseteq Y$. A block $Y\sm K$ contains $S$ if and only if $K\subseteq Y\sm S$. Of the points in $Y\sm S$, exactly $j+1$ belong to $E$ and $k-j$ lie outside $E$. Choosing $i$ of the former and $t-i$ of the latter for $K$ gives, by~\eqref{invcoef}, a total absolute weight of
$$
u_j=\frac{w}{k}\sum_{i=0}^t
\frac{\binom{j+1}{i}\binom{k-j}{t-i}}{\binom ti}
\leq \frac{2w(j+1)}{\binom kj}.
$$
Only the terms $i=j-1,j,j+1$ can be nonzero. The middle term including the factor $w/k$ equals $w(j+1)/\binom kj$. Each neighbour, when present, is half the middle term. In particular, $u_j\leq2w$ for $0\leq j\leq s$.

Fix the intersection $S\cap E$ of size $s-j$. Extend it to an $s$-set in $\binom{n-s+j}j$ ways. Each extension belongs to at most $F_0/w$ occurrences in $P/w$. Every occurrence with the prescribed intersection is counted $j+1$ times, since its $s$-subsets containing $S\cap E$ are obtained by omitting one of the $j+1$ points of $E\sm S$. A uniform $k$-set chosen outside $E$ contains all $j$ points of $S\sm E$ with probability $(k)_j/(n-t)_j$. Thus for the prescribed intersection the expected number of occurrences with $S\subseteq Y$ is at most
$$
\frac{F_0}{w(j+1)}\binom{n-s+j}j\frac{(k)_j}{(n-t)_j}
=\frac{F_0}{w(j+1)}\binom kj\frac{(n-s+j)_j}{(n-t)_j}.
$$
Since the numerator and denominator of each factor in the ratio differ by $j+1$, we have
$$
\frac{(n-s+j)_j}{(n-t)_j}
\leq\exp\left(\frac{tk}{n-2t}\right)<1.001,
$$
where we used $1+x\leq\exp(x)$ and $j(j+1)\leq tk$. Multiplying by $u_j$ and summing over the $\binom sj$ possible intersections for each $j$ gives an expected contribution at $S$ of at most
$$
\frac{1.001 F_0}{w}\sum_{j=0}^s\binom sj\frac{\binom kj}{j+1}u_j
\leq 1.001\cdot2^t F_0.
$$
Indeed, the factor $\binom kj/(j+1)$ cancels with its reciprocal in the bound for $u_j$, leaving $2\sum_j\binom sj=2^t$.

Apply Lemma~\ref{averaging} with $\gamma=1/20$, $B=2w$ and $L\leq N^s$. We have
$$
\frac{2w\log L}{2^t F_0}\leq
\frac{3\ell s\log3}{2^t A_{t,\ell}R}<10^{-5}
$$
since $A_{t,\ell}\geq9\ell s/2$. Now $(1.001/20+10^{-5})/\log(21/20)<1.027$ gives the asserted degree bound. By~\eqref{invcoef} each occurrence contributes its signed multiple of $w\delta_E$ to the boundary, so $\bd D_2=P$ for every choice of the sets $Y$.
\end{proof}

\begin{proof}[Proof of Proposition~\ref{sparse}]
Put $D=D_0+D_1+D_2$. By the definition of $P$ and Lemma~\ref{exact} we have $\bd D=\LL$. Since $2.054+2^{-t}+1.027/(A_{t,\ell}R)<2.12$, inequality~\eqref{Vcap} gives
\begin{equation*}
\Delta_s(D)\leq V_0+1.027\cdot2^t(w+2V_0)
\leq2.12\cdot2^t A_{t,\ell}wR=D_*.\qedhere
\end{equation*}
\end{proof}

\section{The choice of replacement points}\label{sec:trades}

By Proposition~\ref{sparse} we have an integral decomposition $D$ of $\LL$ satisfying~\eqref{degreebound}. We use this bound to choose the replacement points so that the trades of Section~\ref{sec:sketch} can be carried out without removing any block of $\T$ twice. For related work on negative coefficients in integral designs see Hartman~\cite{Hartman}.

\subsection{Pairings and octahedral trades}

Since $\bd D=\LL$, at each face $E$ the number of positive occurrences exceeds the number of negative occurrences by $\LL_E$. Pair each negative occurrence with a positive occurrence at $E$. One positive occurrence remains unpaired if $E\in\LL$ and none otherwise. At each face assign a separate variable to each pair and to the unpaired occurrence, if any. The value of the variable will be the new point adjoined to that face.

For an occurrence of sign $\varepsilon$ on $B=\{x_1,\ldots,x_k\}$ denote its variable at $B\sm\{x_i\}$ by $y_i$. Each occurrence has $k$ distinct variables. Two occurrences sharing a variable have opposite signs. Since all copies of a block in $D$ have the same sign, these occurrences have different underlying blocks. Two distinct $k$-sets share at most one face, so two occurrences share at most one variable.

Replacing $x_i$ by $y_i$ retains the face $B\sm\{x_i\}$. Making all $k$ single replacements retains every face of $B$ once but introduces further faces. To cancel the latter we subtract the terms with two replacements, add those with three and continue with alternating signs. For $I\subseteq[k]$ put $B_I=\{x_i:i\notin I\}\cup\{y_i:i\in I\}$. Replace each signed occurrence as follows.
\begin{equation}\label{expand}
\varepsilon\delta_B \;\longmapsto\; \sum_{\varnothing\neq I\subseteq[k]} \varepsilon(-1)^{|I|+1}\delta_{B_I}.
\end{equation}
Indeed, writing each point for its indeterminate as in Section~\ref{sec:aux}, we have
$$
\varepsilon\delta_B-\sum_{\varnothing\ne I\subseteq[k]}
\varepsilon(-1)^{|I|+1}\delta_{B_I}
=\varepsilon\prod_{i=1}^k(x_i-y_i).
$$
Since $\bd$ annihilates each difference, the product rule gives zero boundary for the right-hand side. This is the usual octahedral trade~\cite{GLL,KT,Kexist,Keevash}. The identity holds whenever the $2k$ points at the occurrence are distinct.

For two occurrences paired at $E$ the terms replacing only the point outside $E$ are copies of $E\cup\{y\}$ with opposite signs and the same variable $y$. Cancel these terms before assigning values to the variables. Let $\PP$ and $\MM$ be the lists of remaining positive and negative terms, with multiplicities. For every assignment giving $2k$ distinct points at each occurrence we have
\begin{equation}\label{expanded}
\bd(\PP-\MM) = \bd D = \LL.
\end{equation}
The only surviving single replacements are the positive terms $E\cup\{y_E\}$, one for each $E\in\LL$. By~\eqref{expand} a negative term from a positive occurrence has an even number of replacements, at least two. A negative term from a negative occurrence has an odd number, at least three. Thus every negative term retains at most $k-2=s$ old points. We shall use the stronger bound of three replacements when two occurrences share a variable.

\subsection{Removals at a single occurrence}

For $C=\{c_1,\ldots,c_k\}\in\MM$ put $\eta=\sigma(C)$. To use the exchange of Section~\ref{sec:sketch} we need the lines $c_i+\FF_3\eta$ to be disjoint triples in $X$. We must also ensure that no two negative terms require the removal of the same block of $\T$. We first deal with all the negative terms arising from a single occurrence.

View $V$ as a vector space over $\FF_3$. To distinguish the points on the lines we shall compare their coefficients of the $y_i$. We also need the points on the lines to avoid $H$. We accordingly define the \emph{local bad event} at the occurrence by
\begin{equation}\label{localbad}
\sum_{i=1}^k\alpha_i x_i+\sum_{i=1}^k\beta_i y_i\in H\cup\{0\}
\quad\text{for some }\alpha,\beta\in\FF_3^k\text{ with }\beta\ne0.
\end{equation}
If~\eqref{localbad} is avoided, the $y_i$ are linearly independent modulo the span of the old points. In particular two linear combinations of the old and new points representing the same vector have the same coefficient of each $y_i$. Also each $y_i$ avoids $H$. It follows that the $2k$ points are distinct elements of $X$.

For the probability estimates choose the variables independently and uniformly from $V$, using the same variable at both members of each pair. Fix $\alpha,\beta$ in~\eqref{localbad} and fix all variables except one $y_i$ with $\beta_i\ne0$. The sum is uniform on $V$ and belongs to $H\cup\{0\}$ with probability at most $(h+1)/N$. Summing over fewer than $3^{2k}$ coefficient pairs gives an upper bound of $3^{2k}(h+1)/N$ for the probability of a local bad event.

\begin{Lemma}\label{lines}
Suppose that~\eqref{localbad} is avoided at a signed occurrence. Then the following hold.
\begin{enumerate}
\item[(a)] For every negative term $C$ remaining at this occurrence, $\eta=\sigma(C)\ne0$, the $k$ lines $c_i+\FF_3\eta$ are disjoint $3$-subsets of $X$ and $\OO(C)\subseteq\T$.
\item[(b)] No block to be removed occurs twice among the families $\OO(C)$ at this occurrence.
\end{enumerate}
\end{Lemma}

\begin{proof}
(a) Let $J$ be the set of replaced positions in $C$. Each $y_i$ with $i\in J$ has coefficient one in $\eta$, so $\eta\ne0$. For $\gamma\ne0$ take $r\in J\sm\{i\}$, which exists since $|J|\geq2$. The coefficient of $y_r$ in $c_i+\gamma\eta$ is $\gamma$, so this point avoids $H$. For $\gamma=0$ the point is $c_i\in X$.

If two lines met, we would have $c_i-c_j=\gamma\eta$ for some $i\ne j$ and $\gamma\ne0$. On the right all $|J|\geq2$ replacement variables in $C$ have the same nonzero coefficient. On the left at most two occur, and if both occur their coefficients are $1$ and $-1$. Since these are distinct in $\FF_3$, the equality is impossible. The sum formula for $C(u)$ in Section~\ref{sec:sketch} gives $\OO(C)\subseteq\T$.

\smallskip
(b) For fixed $J$ distinct vectors $u$ give distinct blocks since the lines are disjoint. To compare different replacement sets, list the points of $C(u)$ in the order of the lines. For $i\in J$ the variable $y_i$ occurs in $c_i$ and in $\eta$. Its column of coefficients in the list is $\mathbf e_i+u$, where $\mathbf e_i$ is the $i$-th unit vector of $\FF_3^k$. The variable disappears from the entire list precisely when $u=-\mathbf e_i$. At most one variable can disappear.

If two blocks agree, a permutation makes their lists agree. Since~\eqref{localbad} does not occur, the same replacement variables have nonzero coefficients in both lists. Both replacement sets have the same parity since both terms are negative at the same occurrence. If the sets are different, each must therefore have lost one variable. Write the sets as $K\cup\{i\}$ and $K\cup\{j\}$ with $i\ne j$. Since each set has size at least two, $K\ne\varnothing$. The parameter vectors must be $-\mathbf e_i$ and $-\mathbf e_j$.

Put $\tau=\sigma(B_K)$. For the first block the point at position $i$ is $y_i-(\tau-x_i+y_i)=x_i-\tau$. The analogous point in the second block is $x_j-\tau$. Removing the $k-2$ common entries leaves
$$
\{x_j,x_i-\tau\}=\{x_i,x_j-\tau\}.
$$
Since $x_i\ne x_j$, the equality forces $\tau=0$. But $B_K$ contains a replacement point, contradicting the avoidance of~\eqref{localbad}.
\end{proof}

\subsection{Collisions between occurrences}

For a fixed signed occurrence we must compare each proposed removal with the removals at every other occurrence. Suppose we know the translated points in order and the corresponding coefficients $u_i$. To recover all the points before translation it suffices to know their sum $\eta$. We shall count the possible matches by considering the $N$ choices of $\eta\in V$.

A proposed removal is indexed by a pair $(J,u)$, where $J$ is the replacement set of a surviving negative term and $\sum_i u_i=-1$. Call this pair a \emph{trade entry}. At one occurrence at most $2^{k-1}$ sets $J$ have the required parity. For each there are $3^t$ choices of $u$, giving at most $P=6^t$ entries. The ordered list for an entry is
$$
(c_1+u_1\eta,\ldots,c_k+u_k\eta),\qquad \eta=\sum_i c_i.
$$
Each list has sum zero even if a local bad event occurs and some points coincide. For an unordered pair of distinct occurrences we say that a \emph{collision} occurs if an entry at one occurrence and an entry at the other give the same list up to a permutation.

At a positive occurrence the replacement sets for negative terms are the nonempty even subsets of $[k]$. At a negative occurrence they are the odd subsets of size at least three. The proportion of subsets of $[k]$ in these two classes is
$$
\rho_t=\frac{2^k-k-1}{2^k}=1-\frac{t+2}{2^{t+1}}.
$$

\begin{Lemma}\label{collision}
Suppose $\bd D=\LL$ and $\Delta_s(D)\leq D_*$. Under independent uniform choices of the replacement variables in $V$, the sum of the probabilities of the collision events involving a fixed signed occurrence is at most
$$
\frac{P^2}{N}\bigl((t+1)^2 + \rho_t(2D_*+w)\bigr).
$$
\end{Lemma}

\begin{proof}
Fix a signed occurrence. We bound the sum of collision probabilities by adding the probabilities of matches between individual entries.

\smallskip
\noindent\emph{Case 1. The two occurrences share a variable.}
There are at most $k$ such other occurrences. The two occurrences have opposite signs and share just one variable. At the negative occurrence each surviving negative term uses at least three replacement variables. At most one of them is shared with the positive occurrence and at most one has zero coefficient column $\mathbf e_i+u$. Thus some unshared variable has a nonzero coefficient in a coordinate of the list at the negative occurrence. With all other variables fixed, this coordinate is uniform on $V$ and the list at the positive occurrence is fixed. The probability that the coordinate equals one of the $k$ points of the other list is at most $k/N$. Summing over at most $k$ other occurrences and at most $P^2$ pairs of entries gives $k^2P^2/N$.

\smallskip
\noindent\emph{Case 2. The two occurrences use disjoint sets of variables.}
Fix an entry of the given occurrence and condition on all the replacement variables at this occurrence. Its ordered list is now a fixed tuple $(b_1,\ldots,b_k)\in V^k$. Allow each competing occurrence to be ordered in all $k!$ ways. This accounts for all alignments of the two lists since reordering the points also permutes the replacement set and the parameter vector. Fix the competing entry $(J,u)$ in this order and put $l=k-|J|\leq s$.

For the two ordered lists to agree, the points of the competing term before translation must satisfy
$$
c_i=b_i-u_i\eta\quad(1\leq i\leq k),\qquad \eta=\sum_{i=1}^k c_i.
$$
Since $\sum_i b_i=0$ and $\sum_i u_i=-1$, we have $\sum_i(b_i-u_i\eta)=\eta$ for every $\eta\in V$. Each choice of $\eta$ therefore gives exactly one list to consider before translation.

Fix $\eta\in V$. The parity of $|J|$ determines the sign of the competing occurrence. Through each $s$-set $S$ the numbers of positive and negative occurrences sum to $d_S(D)\leq D_*$. Since $\bd D=\LL$ and each block through $S$ contains two faces through $S$, their difference is $d_S(\LL)/2\leq w/2$. Thus at most $D_\pm=(D_*+w/2)/2$ occurrences of either sign contain $S$.

The points $b_i-u_i\eta$ for $i\notin J$ specify an ordered list of $l$ old points. If they are not distinct elements of $X$, no competing occurrence qualifies. Otherwise extend their $l$-set to an $s$-subset of $X$ in at most $\binom{N-l}{s-l}$ ways. Each occurrence of the required sign containing this $l$-set is counted $\binom{k-l}{s-l}$ times. Since the $l$ old points already occupy prescribed positions, only the remaining $k-l$ points of the occurrence have to be ordered. This gives $(k-l)!$ possibilities. As $k=s+2$, the number of ordered competing occurrences is at most
$$
(k-l)!\,D_\pm\frac{\binom{N-l}{s-l}}{\binom{k-l}{s-l}}
=2D_\pm(N-l)_{s-l}.
$$

Since the competing occurrence shares no variable with the given occurrence, the $k-l$ replacement variables in positions $i\in J$ remain independent and uniform on $V$ under the conditioning. The probability that they take the prescribed values $b_i-u_i\eta$ is $N^{-(k-l)}$. Summing over the ordered occurrences and all $\eta\in V$ gives, for fixed $(J,u)$, a sum of conditional probabilities of at most
$$
N\cdot2D_\pm(N-l)_{s-l}\cdot N^{-(k-l)}
\leq2D_\pm N^{1+s-k}=\frac{2D_\pm}{N}.
$$
Since this bound does not depend on $(b_1,\ldots,b_k)$, it holds unconditionally.

There are $2^{k-1}-1$ nonempty even replacement sets at a positive occurrence and $2^{k-1}-k$ odd sets of size at least three at a negative occurrence. Including the $3^t$ choices of $u$ gives $(2^k-k-1)3^t=2\rho_t P$ possible competing entries over the two signs. Summing over these and the at most $P$ entries at the given occurrence gives $P(2\rho_t P)(2D_\pm)/N=\rho_t(2D_*+w)P^2/N$ in Case~2. Adding the bound in Case~1 proves the lemma.
\end{proof}

\subsection{The dependency bound}

Two occurrences paired at a face share a replacement variable. Changing its value to remove a collision may introduce another collision at either occurrence or cause a local bad event. For the deterministic procedure in Appendix~\ref{app:trees} we need to bound the sum of the probabilities of all events affected by changes to the variables of one event.

Take as the \emph{support} of a local event all $k$ variables at its occurrence and as the support of a collision all variables at the two occurrences. Let $\mathcal E$ be the collection of these events. For $E\in\mathcal E$ let $\Gamma^+(E)$ consist of all events whose supports meet that of $E$, including $E$ itself. Put
$$
\delta=\max_{E\in\mathcal E}\sum_{F\in\Gamma^+(E)}\Prob(F),
$$
with $\delta=0$ if $\mathcal E$ is empty.

Let $\mathcal R_E$ consist of the occurrences using at least one variable in the support of $E$. Each of the at most $2k$ variables belongs to at most two occurrences, so $|\mathcal R_E|\leq4k$. Every event in $\Gamma^+(E)$ involves an occurrence in $\mathcal R_E$. Summing the local probability bound and the bound in Lemma~\ref{collision} over $\mathcal R_E$ gives the first inequality below. Put $\lambda_t=\frac{53}{25}(1+32\rho_t)$. Then
\begin{equation}\label{slack}
\begin{aligned}
4\delta&\leq\frac{16k}{N}\bigl(3^{2k}(h+1)+36^t(k^2+\rho_t(2D_*+w))\bigr)\\
&\leq\frac{\lambda_t k A_{t,\ell}w\,72^t}{R^2}.
\end{aligned}
\end{equation}
For the second inequality use $3^{2k}\leq36^t$, $h+1\leq w$, $\rho_t\leq1$ and $16(k^2+2w)\leq D_*$. The resulting bound is $(1+32\rho_t)k\,36^tD_*/N$. Substituting~\eqref{degreebound} gives~\eqref{slack}.

To apply Lemma~\ref{table} we need $4\delta\leq N^{-1/512}$. Since $N=R^3$, it suffices to bound the numerator on the right of~\eqref{slack} by $R^{2-3/512}$. With $R=3^\ell$ we impose the conditions
\begin{equation}\label{num}
\ell\geq 2t+8 \qquad\text{and}\qquad \bigl((t+1)\lambda_t A_{t,\ell} w\, 72^t\bigr)^{512} \leq 3^{1021\ell}.
\end{equation}
In Appendix~\ref{app:uniform} we show that~\eqref{num} implies~\eqref{sizes} and holds for all $\ell\geq3t+5$.

Summing the absolute degrees over the $s$-sets bounds the number of signed occurrences by $D_*N^s$. By~\eqref{degreebound} and~\eqref{num} we have $D_*<N$. The total number of local events and unordered pairs of occurrences is therefore at most $N^{2k}$.

\section{Proof of the main theorem}\label{sec:proof}

We first give the construction for the full range of parameters allowed by~\eqref{num}. This gives some orders smaller than those in Theorem~\ref{main-uniform}. We include the dependence on $t$ in the running time.

\begin{Proposition}\label{main-quant}
Let $t,\ell,h$ be integers with $t\geq4$ and $\ell$ satisfying~\eqref{num}. Put $w=\lcm(1,\ldots,t+1)$ and $n=3^{3\ell}-h$. If $0\leq h\leq w-t$ and $\gcd(n-t,w)=1$, then an $S(t,t+1,n)$ can be constructed deterministically in $n^{O(t^3)}$ bit operations.
\end{Proposition}

\subsection{The block collection}

Put $V=\FF_{3^\ell}^3$. We may prescribe any $h$-subset $H$ of $V$. If none is prescribed, take the first $h$ points in the order of Appendix~\ref{app:parameters}. Form the zero-sum packing $\T$ on $X=V\sm H$ and its leave $\LL$ as in Lemma~\ref{leave-props}. By Lemma~\ref{admissible-equiv} the order $n$ is admissible. Since~\eqref{num} implies~\eqref{sizes}, Proposition~\ref{sparse} gives an integral vector $D$ with $\bd D=\LL$ and $\Delta_s(D)\leq D_*$.

Pair the occurrences through each face and make the replacement~\eqref{expand}. Cancel the single replacements belonging to pairs to obtain the two lists $\PP,\MM$. To choose values for their variables, use Lemma~\ref{table} with $r=k$. Indeed, $k\geq5$ and $N\geq3^{51}$. There are at most $N^{2k}$ bad events and each involves at most $2k$ variables. By~\eqref{slack} and~\eqref{num} we have $4\delta\leq N^{-1/512}$. We can test a local event by enumerating the coefficient pairs in~\eqref{localbad} and a collision by comparing all pairs of trade entries up to permutation. Both tests take $N^{O(t)}$ bit operations. The lemma therefore gives a deterministic assignment avoiding all bad events.

For each $C\in\MM$, remove $\OO(C)$ from $\T$ and insert $\UU(C)\sm\{C\}$. By Lemma~\ref{lines} all the removed blocks belong to $\T$ and none is removed twice at one occurrence. The absence of collisions ensures that different occurrences remove disjoint collections. Insert also every term in $\PP$. The resulting block vector is
\begin{equation}\label{output}
\B = \T + \PP + \sum_{C\in\MM}\bigl(\UU(C)-\delta_C-\OO(C)\bigr).
\end{equation}
The disjointness of the removals ensures that every entry of $\B$ is a nonnegative integer. Since $\bd\OO(C)=\bd\UU(C)$, the net change in the boundary for each negative term is $-\bd\delta_C$. By~\eqref{expanded},
$$
\bd\B=\bd\T+\bd(\PP-\MM)=\bd\T+\LL=\one.
$$
A block of multiplicity at least two would give each of its faces weight at least two. Thus $\B$ is a $\{0,1\}$-vector and $(X,\B)$ is an $S(t,t+1,n)$.

\subsection{Running time}\label{sec:complexity}

We complete the proof of Proposition~\ref{main-quant} by counting bit operations. Since $h\leq w-t<3^{t+1}$, we have $N\leq2n$.

\smallskip
\noindent\emph{The field and the packing.}
Examine the $R$ monic polynomials of degree $\ell$ over $\FF_3$ in order until an irreducible one is found. For each candidate it suffices to test divisibility by the monic polynomials of positive degree at most $\ell/2$, of which there are fewer than $3^{\lfloor\ell/2\rfloor+1}$. This constructs $\FF_R$ in $N^{O(1)}$ bit operations. Enumerating the $k$-sets and the faces gives $\T$ and $\LL$ in $N^{O(t)}$ bit operations.

\smallskip
\noindent\emph{The weights of the blocks.}
Each column, group, profile and test in Sections~\ref{sec:modular} and~\ref{sec:sparse} is specified by $O(t)$ points, labels or indices, each with $N^{O(1)}$ possibilities. For each group and multiset of label pairs there are at most $N^{2k}$ tuples of representatives and single points. For a given tuple we can enumerate both lists and evaluate all tests in $N^{O(t)}$ bit operations. The matrix $M$ has $N^{O(t)}$ rows and columns. Since $w<3^{t+1}$, the congruences can be solved by the procedure in Appendix~\ref{app:parameters} in $N^{O(t)}$ bit operations.

We must also bound the bit lengths of the rational numbers in~\eqref{estimator}. Each tuple probability is a product of at most $2k$ reciprocals of integers at most $N$. A common denominator is therefore $(N!)^{2k}$. For the choices of $z_\beta$ we can use $N!$ and for the extensions of a face we can use $\binom{n-t}k$. Each of these denominators has $N^{O(t)}$ bits.

Summing the absolute degrees of $P/w$ gives at most $F_0N^s/w$ occurrences. The three applications of Lemma~\ref{averaging} therefore involve $N^{O(t)}$ choices in all. Each weight $P_j$ is a product of $N^{O(t)}$ rational numbers of $N^{O(t)}$ bits each. Thus we can compute and compare the sums in~\eqref{estimator} exactly and form $D_0,D_1,D_2$ in $N^{O(t)}$ bit operations.

\smallskip
\noindent\emph{The exchanges.}
There are at most $D_*N^s$ signed occurrences. Testing a local event uses at most $3^{2k}$ coefficient pairs. Testing a collision uses at most $6^{2t}k!$ comparisons of ordered lists. By Lemma~\ref{table} the replacement points can be chosen in $N^{O(t^3)}$ bit operations. Forming the collections in~\eqref{output} and sorting the resulting blocks takes $N^{O(t)}$ further bit operations. The total is $n^{O(t^3)}$, which proves Proposition~\ref{main-quant}.

\begin{proof}[Proof of Theorem~\ref{main-uniform}]
By Appendix~\ref{app:uniform} every $\ell\geq3t+5$ satisfies~\eqref{num}. The result follows from Proposition~\ref{main-quant}.
\end{proof}

\section{Orders and blocks of the constructed systems}\label{sec:remarks}

The choice of $h$ in Corollary~\ref{family} is independent of $\ell$. For a given $\ell$ we can sometimes delete more points and thus obtain a smaller order.

\subsection{Two families of strength six}

For $t=6$ we have $w=420$ and $3t+5=23$. Corollary~\ref{family} gives $h=344$. When $\ell=23$ we may take $h=410$. We also consider $h=2$ as in the example in Section~\ref{sec:packing}.

\begin{Corollary}\label{six-family}
For each integer $j\geq0$ both
$$
S(6,7,3^{75+12j}-2) \qquad\text{and}\qquad S(6,7,3^{69+12j}-410)
$$
admit deterministic polynomial-time constructions.
\end{Corollary}

\begin{proof}
For $h=2$ the integer $27^\ell-8$ is coprime to $6$. Since $27\equiv2\pmod5$ and $27\equiv-1\pmod7$, it is divisible by $5$ precisely when $\ell\equiv3\pmod4$ and by $7$ precisely when $\ell$ is even. Thus $\gcd(27^\ell-8,420)=1$ if and only if $\ell\equiv1\pmod4$. The least such $\ell\geq23$ is $25$.

For $h=410$ take $\ell=23+4j$. Then $27^\ell-416$ is congruent to $1$ modulo $6$, to $2$ modulo $5$ and to $3$ modulo $7$. Hence $\gcd(27^\ell-416,420)=1$. The result follows from Theorem~\ref{main-uniform} and Proposition~\ref{main-quant}.
\end{proof}

Take $X=\FF_{3^{25}}^3\sm\{000,001\}$ and recall the uncovered face $E=\{100,200,010,020,110,220\}$ in Section~\ref{sec:packing}. The unpaired positive occurrence at $E$ gives the block $E\cup\{y_E\}$ in~\eqref{output}. We claim that $y_E\notin\FF_3^3$. Otherwise choose $a\in\{1,-1\}$ so that the last coordinate of $ay_E$ is $0$ or $1$. Since $E$ spans $\FF_3^2\times\{0\}$, we can add an $\FF_3$-linear combination of the points of $E$ to $ay_E$ to obtain $000$ or $001$. This contradicts the avoidance of~\eqref{localbad} at the unpaired occurrence.

For each $x\in E$ the face $(E\sm\{x\})\cup\{y_E\}$ is therefore covered in the initial packing by
$$
(E\sm\{x\})\cup\{y_E,x-y_E\}.
$$
The six blocks have distinct intersections with $E$. Since $E\cup\{y_E\}$ covers all six faces in the final system, all six blocks must have been removed.

\subsection{Further orders}

For fixed $t$ and $h$ the condition $\gcd(27^\ell-h-t,w)=1$ depends only on the residues of $27^\ell$ modulo the prime divisors of $w$. The residue modulo $3$ is always zero. For each prime $p\leq t+1$ other than $3$ let $\operatorname{ord}_p(27)$ denote the multiplicative order of $27$ modulo $p$. Put
$$
d_t=\lcm\{\operatorname{ord}_p(27):p\leq t+1\text{ prime},\ p\ne3\}.
$$
Then $27^{\ell+d_t}\equiv27^\ell\pmod p$ for every prime $p\mid w$. By Appendix~\ref{app:uniform}, condition~\eqref{num} continues to hold as $\ell$ increases. Hence if $(\ell,h)$ satisfies the hypotheses of Proposition~\ref{main-quant}, so does $(\ell+jd_t,h)$ for every integer $j\geq0$.

Let $\ell_0(t)$ be the least integer $\ell$ satisfying~\eqref{num}. Table~\ref{tab:parameters} compares two choices of $h$. The value $w-g-t$ in Corollary~\ref{family} works for every $\ell\geq\ell_0(t)$. For $\ell=\ell_0(t)$ the smallest order given by Proposition~\ref{main-quant} is obtained by taking the largest $h\leq w-t$ for which $\gcd(27^{\ell_0(t)}-h-t,w)=1$. The last column gives this value of $h$.

\begin{table}[htbp]
\centering\small\setstretch{1.0}
\caption{Parameters of Proposition~\ref{main-quant} for $4\leq t\leq 12$.}\label{tab:parameters}
\begin{tabular}{rrrrrr}
\toprule
$t$ & $w$ & $\ell_0$ & $3\ell_0$ & $w-g-t$ & Largest $h$ at $\ell_0$ \\
\midrule
4 & 60 & 17 & 51 & 46 & 54 \\
5 & 60 & 20 & 60 & 45 & 53 \\
6 & 420 & 23 & 69 & 344 & 410 \\
7 & 840 & 26 & 78 & 763 & 831 \\
8 & 2520 & 29 & 87 & 2442 & 2510 \\
9 & 2520 & 31 & 93 & 2441 & 2507 \\
10 & 27720 & 35 & 105 & 26940 & 27706 \\
11 & 27720 & 37 & 111 & 26939 & 27707 \\
12 & 360360 & 40 & 120 & 350338 & 360346 \\
\bottomrule
\end{tabular}
\end{table}

For $t=4,5$ we have $w=60$ and $g=10$. The penultimate column gives $S(4,5,3^{51+3j}-46)$ and $S(5,6,3^{60+3j}-45)$ for all $j\geq0$. For $4\leq t\leq9$ we have $d_t=4$. Thus the last column gives the second family in Corollary~\ref{six-family} and, for example,
$$
S(4,5,3^{51+12j}-54),\quad S(5,6,3^{60+12j}-53),\quad S(7,8,3^{78+12j}-831).
$$

For $t=7$ we can take $h=1$ and $\ell=29+4j$ since $\gcd(27^{29}-8,840)=1$. For $t=10$ take $h=0$ and $\ell=35+4j$. Then $27^\ell-10$ is coprime to $30$ and is congruent to $3$ modulo $7$. Since $3^5\equiv1\pmod{11}$, we have $(27^\ell)^5\equiv1\pmod{11}$ and hence $27^\ell\not\equiv-1\pmod{11}$. Thus for each integer $j\geq0$ we obtain
$$
S(7,8,3^{87+12j}-1)\qquad\text{and}\qquad S(10,11,3^{105+12j}).
$$
Deriving the second system at a point gives an $S(9,10,3^{105+12j}-1)$.

\medskip
\noindent\emph{Remark.} For $t=6$, the least order obtained from Proposition~\ref{main-quant} is $3^{69}-410$. By a different construction over $\FF_2$, we can reduce this order to $2^{42}-15$ while retaining a deterministic polynomial-time algorithm. The details will be given in a separate paper.

\subsection{The proportion of zero-sum blocks}

Each block of the final system with nonzero sum must have been inserted in~\eqref{output}. We use the bound on the absolute degrees of $D$ to estimate the number of insertions.

\begin{Corollary}\label{retained-proportion}
Let $(X,\B)$ be a Steiner system $S(t,t+1,n)$ obtained by the construction of Proposition~\ref{main-quant} and let $\T$ be the initial zero-sum packing on $X$. Then
$$
\frac{|\B\cap\T|}{|\B|}\geq 1-\frac{2\cdot6^tD_*}{n-t+1},
$$
where $D_*$ is given in~\eqref{degreebound}. For fixed $t$ the proportion of blocks of $\B$ with nonzero sum is $O_t(n^{-2/3}\log n)$ as $n\to\infty$.
\end{Corollary}

\begin{proof}
Each signed occurrence in $D$ is counted $\binom{t+1}2$ times in the sum of $d_S(D)$ over all $(t-1)$-subsets $S$ of $X$. Hence by~\eqref{degreebound},
$$
\binom{t+1}2\sum_{B\in\binom X{t+1}}|D_B|
=\sum_{S\in\binom X{t-1}}d_S(D)
\leq\binom n{t-1}D_*.
$$
A $(t+1)$-set has $2^t$ subsets of odd size and $2^t$ subsets of even size. Hence each signed occurrence gives at most $2^t$ terms of each sign in~\eqref{expand}. After cancellation each positive term contributes one block to~\eqref{output}. For each negative term $C$ we insert $\UU(C)\sm\{C\}$. In the definition of $\UU(C)$ the first $t$ coordinates of $u$ can be chosen arbitrarily and determine the last coordinate. Thus $|\UU(C)|=3^t$ and each signed occurrence accounts for at most $2^t+2^t(3^t-1)=6^t$ insertions.

It follows that $|\B\sm\T|\leq 6^t\sum_{B\in\binom X{t+1}}|D_B|$. Since $|\B|=\binom nt/(t+1)$, we have
$$
\frac{|\B\sm\T|}{|\B|}
\leq\frac{6^t(t+1)\binom n{t-1}D_*}{\binom nt\binom{t+1}2}
=\frac{2\cdot6^tD_*}{n-t+1}.
$$
For fixed $t$ we have $D_*=O_t(R\log R)$ by~\eqref{degreebound}. Since $n=R^3-h$ and $0\leq h\leq w-t$, the asymptotic estimate follows.
\end{proof}

For example, taking $t=6$, $\ell=23$ and $h=410$ in Corollary~\ref{retained-proportion} shows that the proportion of blocks with nonzero sum in the resulting $S(6,7,3^{69}-410)$ is less than $1.55\times10^{-7}$.

We next give a sufficient condition for a particular block of $\T$ to remain in the system for every choice of the replacement points.

\begin{Corollary}\label{retained}
Let $(X,\B)$ be a Steiner system $S(t,t+1,n)$ obtained by the construction of Proposition~\ref{main-quant} on $X\subseteq\FF_{3^\ell}^3$. Let $B$ be a zero-sum $(t+1)$-subset of $X$. If every $(t-1)$-subset of $B$ spans the same $\FF_3$-subspace as $B$, then $B\in\B$.
\end{Corollary}

\begin{proof}
Suppose that $B$ is removed. Then $B=C(u)$ for some negative term $C=\{c_1,\ldots,c_k\}$ in $\MM$. Since all negative terms with a single replacement have been cancelled, at least two points of $C$ are replacement points, say $c_i=y_i$ and $c_j=y_j$. Since~\eqref{localbad} does not occur, the replacement points at this occurrence are linearly independent modulo the span of the original points. We may therefore choose an $\FF_3$-linear functional $\varphi$ on $V$ which vanishes on the original points and on all replacement points except $y_i$ and $y_j$. We prescribe $\varphi(y_i)=1$ and $\varphi(y_j)=-1$.

Since $\varphi(\sigma(C))=0$, we have $\varphi(c_r+u_r\sigma(C))=\varphi(c_r)$ for $1\leq r\leq k$. Thus $k-2=t-1$ points of $B$ lie in the kernel of $\varphi$ and the other two do not. This contradicts the spanning assumption.
\end{proof}

We return to the system of order $3^{75}-2$ on $X=\FF_{3^{25}}^3\sm\{000,001\}$. Let
$$
B=\{010,011,100,101,110,121,210\}.
$$
The seven points have sum zero and lie in distinct one-dimensional subspaces of $\FF_3^3$. Since a two-dimensional space over $\FF_3$ has only $(3^2-1)/(3-1)=4$ one-dimensional subspaces, any five points of $B$ span $\FF_3^3$. By Corollary~\ref{retained}, $B$ is a block of the resulting Steiner system.

\par\medskip
\par\medskip
\par\medskip
\noindent\textbf{Declaration of AI use.} The authors directed the development of the proof with assistance from ChatGPT and independently verified its validity. ChatGPT also supported proofreading. The authors retain full responsibility for the content and correctness of the manuscript.

\appendix

\section{The bound on \texorpdfstring{$\ell$}{ell}}\label{app:uniform}

We show that every $\ell\geq3t+5$ satisfies~\eqref{num} and that every $\ell$ satisfying~\eqref{num} also satisfies~\eqref{sizes}. For fixed $t$ the only factor on the left of~\eqref{num} depending on $\ell$ is $A_{t,\ell}^{512}$. Since $A_{t,\ell}$ is a linear function of $\ell$ with positive constant term, $A_{t,\ell+1}/A_{t,\ell}<2$. The right-hand side increases by a factor of $3^{1021}>2^{512}$. Once the inequality holds, it continues to hold.

\medskip
\noindent\emph{The uniform estimate.}
For $t\geq4$ we have $C_t\leq4t^3$ and $\lambda_t<70$. For $\ell\geq2t+8$ the two factors in $A_{t,\ell}$ are at most $(5/2)t^3$ and $7\ell t$. By Hanson's bound $w<3^{t+1}$~\cite[Theorem~1]{Hanson}, at $\ell=3t+5$ the base on the left of~\eqref{num} is at most
$$
b_t=70(t+1)\cdot(35/2)(3t+5)t^4\cdot3^{t+1}\cdot72^t.
$$
Direct substitution gives $b_{11}^{512}<3^{1021\cdot38}$. For $t\geq11$,
$$
\frac{b_{t+1}}{b_t}=216\frac{t+2}{t+1}\frac{3t+8}{3t+5}\Bigl(\frac{t+1}{t}\Bigr)^4
\leq216\Bigl(\frac{12}{11}\Bigr)^6<3^{3063/512}.
$$
Since $3063=3\cdot1021$, induction proves the bound at $\ell=3t+5$ for all $t\geq11$.

\medskip
\noindent\emph{The smaller values of $t$.}
For the remaining values of $t$ we compute the least exponent $\ell_0(t)$ satisfying~\eqref{num}. We include $t=11,12$ to verify all the values in Table~\ref{tab:parameters}. To clear the denominators put $J=40A_{t,\ell}$ and write $\lambda_t=a/d$, where
\begin{align*}
J&=(3C_t+10)\bigl(4(5t+1)+36\ell(t-1)+15(t-1)(2t-1)\bigr),\\
a&=53\bigl(33\cdot2^{t+1}-32(t+2)\bigr),\qquad d=25\cdot2^{t+1}.
\end{align*}
For each $(t,\ell)$ let $b$ be the integer determined by
$$
3^b(40d)^{512}\leq \bigl(a(t+1)Jw\,72^t\bigr)^{512}<3^{b+1}(40d)^{512}.
$$
In the following array the last two rows give $b-1021\ell$ at consecutive exponents. A positive entry proves failure of the inequality in~\eqref{num} and a negative entry proves strict inequality in the required direction.
$$
\begin{array}{c|rrrrrrrrr}
t&4&5&6&7&8&9&10&11&12\\ \hline
\ell_0&17&20&23&26&29&31&35&37&40\\
\ell=\ell_0-1&963&577&959&664&493&770&109&321&693\\
\ell=\ell_0&-35&-425&-46&-342&-515&-239&-901&-690&-319
\end{array}
$$
Each listed $\ell_0$ lies between $2t+8$ and $3t+5$. Monotonicity proves the asserted minimum in Table~\ref{tab:parameters} and completes the uniform estimate. The first two columns give $\ell\geq17$ for $t=4$ and $\ell\geq20$ for $t=5$ under~\eqref{num}. For $t\geq6$ we already require $\ell\geq2t+8$. This proves~\eqref{sizes} and in particular $N\geq3^{51}$.

\section{A deterministic resampling algorithm}\label{app:trees}

The resampling algorithm of Moser and Tardos~\cite{MT} for the Lov\'asz local lemma~\cite{EL} starts with an assignment of values to the variables. At each step the algorithm selects a bad event that holds and resamples all the variables on which it depends. To choose the replacement points deterministically, we construct a finite table of values with one row for each variable so that the algorithm terminates before any row is exhausted.

A \emph{witness tree} records the earlier resamplings that could have contributed to an event holding at a given step. Moser and Tardos~\cite[Section~5]{MT} use such trees for a deterministic algorithm when each event has a bounded number of neighbours (see also~\cite{CGH}). In our construction a single occurrence can be compared with every other occurrence. We use the sum of the probabilities of the neighbouring events to bound the sizes of the trees we need to examine.

\begin{Lemma}\label{table}
Let $r\geq5$ and $N\geq3^{51}$ be integers. Let $\mathcal E$ be a family of at most $N^{2r}$ events on independent uniform $N$-valued variables. Each event is determined by a specified nonempty set of at most $2r$ variables, called its support. Let $\Gamma^+(E)$ consist of the events whose supports meet that of $E$, including $E$ itself. For $\mathcal E\ne\varnothing$ suppose that
$$
4\delta\leq N^{-1/512},\qquad
\delta=\max_{E\in\mathcal E}\sum_{F\in\Gamma^+(E)}\Prob(F).
$$
If each event can be tested in $N^{O(r^3)}$ bit operations, an assignment of the variables in the supports avoiding all events can be found deterministically in $N^{O(r^3)}$ bit operations.
\end{Lemma}

\begin{proof}
The assertion is immediate if there are no events. Fix orders on the variables and the events. Put $m_0=1200r$ and $B_0=2rm_0$. Make a table with a row for each variable in a support and columns $0,1,\ldots,B_0$. Each variable initially reads column zero of its row. Whenever some event holds, take the first such event and advance one column in each row in its support. Our aim is to fill the table so that no row advances $m_0$ times.

\smallskip
\noindent\emph{Witness trees of bounded size.}
Consider a finite initial segment $E_1,\ldots,E_T$ of the sequence of resampled events. For step $q$ form a rooted tree $\tau(q)$ with root $v_q$ labelled $E_q$. Scan the earlier steps in reverse order. At step $p$ look for vertices whose labels share a variable with $E_p$. If there are none, skip the step. Otherwise attach a new vertex $v_p$ labelled $E_p$ to a deepest such vertex, breaking ties by insertion order. Depth is the number of edges from the root.

Every earlier resampling of a variable used at the root appears in this tree. In particular, if a row advances for the $m_0$-th time at step $q$ then $|\tau(q)|\geq m_0$. We need an upper bound as well, since we must enumerate the trees before knowing the sequence of events.

When two vertex labels share a variable, the vertex inserted later in the backwards scan lies strictly deeper than the other. Vertices at the same depth therefore have disjoint supports. Each child shares a variable with its parent and no two children can share the same variable with that parent. Thus a vertex has at most $2r$ children.

Let $q$ be the first step with $|\tau(q)|\geq m_0$. For a child $v_c$ of its root, all vertices of the subtree at $v_c$ occur in $\tau(c)$. To see this, follow the path from $v_c$ to a descendant. The step indices decrease along the path and successive labels have intersecting supports. Starting the scan at $c$ therefore inserts every vertex along this path, though not necessarily with the same parent. By minimality of $q$ each such subtree has size at most $m_0-1$. It follows that
$$
m_0\leq|\tau(q)|\leq1+2r(m_0-1)\leq B_0.
$$

\smallskip
\noindent\emph{Compatibility with the resampling table.}
Consider a vertex $v_p$ and a variable $x$ in the support of $E_p$. The column read at step $p$ is the number of earlier resamplings involving $x$. Each of those steps is inserted in the tree, since $v_p$ is already present when we reach it in the backwards scan. They all lie deeper than $v_p$. A later step involving $x$ that appears in the tree lies at smaller depth. We can therefore find the column from the tree alone by counting the strictly deeper vertices whose supports contain $x$.

List all rooted ordered trees with $m_0$ to $B_0$ vertices labelled by events. Call such a tree \emph{valid} if the supports at each depth are pairwise disjoint and the support of each child meets that of its parent. A valid tree is \emph{compatible} with the table if the event at each vertex holds when its variables read the columns specified by the tree. Order the children in each $\tau(q)$ by insertion time. If any row advances $m_0$ times, the first tree of size at least $m_0$ is a compatible valid tree in our list.

\smallskip
\noindent\emph{Construction of the resampling table.}
Temporarily choose all cells independently and uniformly from $[N]$. In a valid tree the vertices using the same variable have different depths, so they read distinct cells of its row. Thus different vertices inspect disjoint cells. The probability of compatibility is the product of the probabilities of the vertex labels.

Fix an ordered tree shape on $i$ vertices. To bound the sum of these products over valid labellings, retain only the condition that the supports of parent and child meet. With the parent label fixed, summing over the label of a leaf gives a factor at most $\delta$. Remove leaves in turn and sum over the root labels last. We obtain the bound $|\mathcal E|\delta^{i-1}$.

A traversal starting at the root and visiting the children in order records one down step and one up step for each edge. The sequence of $2(i-1)$ steps determines the shape, so there are at most $4^{i-1}$ shapes. If $Z$ counts compatible valid trees, then
$$
\E Z\leq N^{2r}\sum_{i=m_0}^{B_0}(4\delta)^{i-1}
\leq10\,N^{2r-(m_0-1)/512}<1.
$$
Here $4\delta\leq3^{-51/512}<0.9$ and $(1200r-1)/512>2r+1.7$ for $r\geq5$.

For each possible value of the next table cell compute the average of $Z$ over the still unfilled cells. To do this for one tree, list the cells read at its vertices. If $d$ of those cells are unfilled, test their $N^d$ assignments and divide the number giving compatibility by $N^d$. Sum these probabilities over the trees. Fill the cell with the first value minimising the sum. The average over the $N$ possible values was the previous conditional expectation, so this procedure never increases it. After the last cell is filled, $Z$ is a nonnegative integer less than one. Thus the table excludes all the required trees.

\smallskip
\noindent\emph{Running time.}
There are at most $\sum_{i=1}^{B_0}4^{i-1}N^{2ri}=N^{O(r^3)}$ labelled trees to examine. Each tree uses at most $2rB_0$ cells, so each conditional probability can be computed by at most $N^{2rB_0}$ assignments with at most $B_0$ event tests per assignment. All denominators divide $N^{2rB_0}$, and the sums have bit length $O(r^3\log N)$. The table has at most $2rN^{2r}$ rows and $B_0+1$ columns. Trying $N$ candidates for each cell therefore costs $N^{O(r^3)}$ bit operations.

Run the resampling procedure on this table. Each step advances at least one row and each row advances fewer than $m_0$ times. The procedure terminates with no event holding. Scanning the events at all steps takes $N^{O(r^3)}$ bit operations in total.
\end{proof}

\section{Implementation of the construction}\label{app:parameters}

\noindent\emph{Solving the congruences.}
The matrix $M$ in Section~\ref{sec:elim-mod-w} may have no entry invertible modulo $w$. For each prime $p\leq k$ let $p^e$ be the largest power of $p$ at most $k$. We solve $M\mathbf a\equiv\mathbf c\pmod{p^e}$ separately for each $p$.

Write each nonzero entry modulo $p^e$ as $p^a u$ with $p\nmid u$. Move the first entry with minimum $a$ to the leading position by row and column interchanges. Multiply the leading row by the inverse of $u$ modulo $p^e$. The leading entry is now $p^a$ and divides every entry. To clear an entry $p^a b$ below it, subtract $b$ times the leading row from that row. Clear the remaining entries of the leading row by column operations in the same way. Apply the row operations to the right-hand side and record the column operations as changes of variables. Repeat on the remaining submatrix until it is zero or empty.

By Lemma~\ref{projected} the system is consistent. In each diagonal congruence $p^az\equiv c\pmod{p^e}$ we therefore have $p^a\mid c$. Take for $z$ the least nonnegative residue of $c/p^a$ modulo $p^{e-a}$. Set the free variables to zero and undo the changes of variables. Apply the Chinese remainder theorem to each coordinate to obtain $\mathbf a$ modulo $w$.

\medskip
\noindent\emph{Ordering the choices.}
Order $\FF_3$ by $0<1<2$. Represent $\FF_R$ using the first monic irreducible polynomial of degree $\ell$ over $\FF_3$ in lexicographic order of the coefficients from degree $\ell-1$ down to zero. Use the same order for field elements. Order tuples lexicographically, sets by their increasing lists and multisets by their nondecreasing lists. Compare copies of the same block by their indices. At each face pair the first negative occurrence with the first positive occurrence and continue in order. Break ties in all minimisations by taking the first minimiser.

Table~\ref{tab:procedures} lists the choices in the order in which they are made.

\begin{table}[H]
\centering\small
\caption{Computing the blocks in Proposition~\ref{main-quant}.}\label{tab:procedures}
\setlength{\tabcolsep}{4pt}
\begin{tabular}{lll}
\toprule
Object & Choice or computation & Reference \\
\midrule
$\FF_R,X,\T,\LL$ & Enumerate the zero-sum blocks & Sections~\ref{sec:packing} and~\ref{sec:complexity} \\
Representatives & Choose one tuple per group and multiset of pairs & Section~\ref{sec:representatives} \\
$D_0,W$ & Solve the congruences and reduce the weights & Section~\ref{sec:elim-mod-w} \\
$y_{\alpha,l},z_\beta,D_1$ & Use the label sum and then~\eqref{estimator} & Section~\ref{sec:aux-choice} \\
$D_2$ & Choose the extra points in~\eqref{invcoef} by~\eqref{estimator} & Section~\ref{sec:exact-corr} \\
$\PP,\MM$ & Pair the occurrences and apply~\eqref{expand} & Section~\ref{sec:trades} \\
Replacement points & Fill the table and resample with $r=t+1$ & Appendix~\ref{app:trees} \\
$\B$ & Remove and insert the blocks in~\eqref{output} & Section~\ref{sec:proof} \\
\bottomrule
\end{tabular}
\end{table}


\begin{thebibliography}{99}
\setlength{\itemsep}{5pt}

\bibitem{Bapat} R. B. Bapat,
Moore--Penrose inverse of set inclusion matrices,
\emph{Linear Algebra Appl.} \textbf{318} (2000), 35--44.




\bibitem{CGH} K. Chandrasekaran, N. Goyal and B. Haeupler,
Deterministic algorithms for the Lov\'asz local lemma,
\emph{SIAM J. Comput.} \textbf{42} (2013), 2132--2155.

\bibitem{Cilleruelo} J. Cilleruelo,
Combinatorial problems in finite fields and Sidon sets,
\emph{Combinatorica} \textbf{32} (2012), 497--511.

\bibitem{DP} M. Delcourt and L. Postle,
Refined absorption: A new proof of the existence conjecture,
preprint, arXiv:2402.17855 (2024).

\bibitem{Denniston} R. H. F. Denniston,
Some new $5$-designs,
\emph{Bull. London Math. Soc.} \textbf{8} (1976), 263--267.

\bibitem{EL} P. Erd\H{o}s and L. Lov\'asz,
Problems and results on 3-chromatic hypergraphs and some related questions,
in \emph{Infinite and Finite Sets}, Vol.~II, North-Holland, Amsterdam, 1975, pp.~609--627.

\bibitem{Farhi} B. Farhi,
An identity involving the least common multiple of binomial coefficients and its application,
\emph{Amer. Math. Monthly} \textbf{116} (2009), 836--839.

\bibitem{Filmus} Y. Filmus,
An orthogonal basis for functions over a slice of the Boolean hypercube,
\emph{Electron. J. Combin.} \textbf{23} (2016), Paper~1.23.

\bibitem{FG} P. Frankl and R. L. Graham,
Old and new proofs of the Erd\H{o}s--Ko--Rado theorem,
\emph{Sichuan Daxue Xuebao} \textbf{26} (1989), Special Issue, 112--122.

\bibitem{GKLO} S. Glock, D. K\"uhn, A. Lo and D. Osthus,
The existence of designs via iterative absorption: Hypergraph $F$-designs for arbitrary $F$,
\emph{Mem. Amer. Math. Soc.} \textbf{284} (2023), no.~1406.

\bibitem{Gottlieb} D. H. Gottlieb,
A certain class of incidence matrices,
\emph{Proc. Amer. Math. Soc.} \textbf{17} (1966), 1233--1237.

\bibitem{GLL} R. L. Graham, S.-Y. R. Li and W.-C. W. Li,
On the structure of $t$-designs,
\emph{SIAM J. Algebraic Discrete Methods} \textbf{1} (1980), 8--14.

\bibitem{GS} R. L. Graham and N. J. A. Sloane,
Lower bounds for constant weight codes,
\emph{IEEE Trans. Inform. Theory} \textbf{26} (1980), 37--43.

\bibitem{GJ} J. E. Graver and W. B. Jurkat,
The module structure of integral designs,
\emph{J. Combin. Theory Ser. A} \textbf{15} (1973), 75--90.

\bibitem{GK} C. Greene and D. J. Kleitman,
Strong versions of Sperner's theorem,
\emph{J. Combin. Theory Ser. A} \textbf{20} (1976), 80--88.


\bibitem{Hanson} D. Hanson,
On the product of the primes,
\emph{Canad. Math. Bull.} \textbf{15} (1972), 33--37.

\bibitem{Hartman} A. Hartman,
Algorithmic aspects of integral designs,
\emph{Australas. J. Combin.} \textbf{18} (1998), 173--182.

\bibitem{Kexist} P. Keevash,
The existence of designs,
Ann. of Math., to appear.

\bibitem{Keevash} P. Keevash,
Counting designs,
\emph{J. Eur. Math. Soc.} \textbf{20} (2018), 903--927.

\bibitem{Kshort} P. Keevash,
A short proof of the existence of designs,
preprint, arXiv:2411.18291 (2024).

\bibitem{KT} G. B. Khosrovshahi and B. Tayfeh-Rezaie,
Trades and $t$-designs,
in \emph{Surveys in Combinatorics 2009}, Cambridge University Press, Cambridge, 2009, pp.~91--112.

\bibitem{KKW} M. Kiermaier, V. Kr\v{c}adinac and A. Wassermann,
Steiner $3$-designs as extensions,
\emph{Des. Codes Cryptogr.} \textbf{94} (2026), Article~157.


\bibitem{KLP} G. Kuperberg, S. Lovett and R. Peled,
Probabilistic existence of regular combinatorial structures,
\emph{Geom. Funct. Anal.} \textbf{27} (2017), 919--972.


\bibitem{MT} R. A. Moser and G. Tardos,
A constructive proof of the general Lov\'asz local lemma,
\emph{J. ACM} \textbf{57} (2010), no.~2, Article~11.


\bibitem{Postle} L. Postle,
Refined absorption: A new proof of the existence conjecture and its applications to extremal and probabilistic design theory,
in \emph{Proceedings of the International Congress of Mathematicians 2026}, Vol.~6, 2026, pp.~212--231.

\bibitem{Raghavan} P. Raghavan,
Probabilistic construction of deterministic algorithms: Approximating packing integer programs,
\emph{J. Comput. System Sci.} \textbf{37} (1988), 130--143.

\bibitem{Simkin} M. Simkin,
$(n,k,k-1)$-Steiner systems in random hypergraphs,
preprint, arXiv:1711.01975 (2017).


\bibitem{Teirlinck} L. Teirlinck,
Non-trivial $t$-designs without repeated blocks exist for all $t$,
\emph{Discrete Math.} \textbf{65} (1987), 301--311.

\bibitem{Wilson73} R. M. Wilson,
The necessary conditions for $t$-designs are sufficient for something,
\emph{Utilitas Math.} \textbf{4} (1973), 207--215.

\bibitem{Wilson90} R. M. Wilson,
A diagonal form for the incidence matrices of $t$-subsets vs.\ $k$-subsets,
\emph{European J. Combin.} \textbf{11} (1990), 609--615.

\bibitem{Witt} E. Witt,
\"Uber Steinersche Systeme,
\emph{Abh. Math. Sem. Univ. Hamburg} \textbf{12} (1938), 265--275.

\bibitem{Yoshizawa} M. Yoshizawa,
On block-schematic Steiner systems: $S(t,t+1,v)$,
\emph{Canad. J. Math.} \textbf{33} (1981), 1432--1438.
\end{thebibliography}
\end{document}